\documentclass[11pt]{amsart}

\usepackage[a4paper,
            bindingoffset=0in,
            left=1in,
            right=1in,
            top=1.2in,
            bottom=1.1in,
            footskip=.25in]{geometry}

\usepackage{mathpazo}
\usepackage{euler}

\usepackage{setspace}
\usepackage[dvipsnames]{xcolor}

\usepackage{tikz}
\usepackage{tikz-cd}

\usepackage{mathtools}

\usepackage{mathrsfs}

\usepackage{graphicx}
\usepackage{enumerate} 

\usepackage{latexsym}
\usepackage{amssymb,hyperref}
\hypersetup{colorlinks,linkcolor={MidnightBlue},citecolor={Maroon},urlcolor={purple}}
\usepackage[utf8]{inputenc}
\usepackage[T1]{fontenc}
\usepackage{epsfig}
\usepackage{amsthm}
\usepackage{amscd}
\usepackage{amsmath}
\usepackage{amsfonts}
\usepackage{graphics}
\newtheorem{theorem}{Theorem}[section]
\newtheorem{lemma}[theorem]{Lemma}
\newtheorem{Notation}[theorem]{Notation}
\newtheorem{corollary}[theorem]{Corollary} 
\newtheorem{prop}[theorem]{Proposition}

\newtheorem*{theorem*}{Theorem} 
\newtheorem*{corollary*}{Corollary}
\theoremstyle{definition}
\newtheorem{example}[theorem]{Example}

\newtheorem{remark}[theorem]{Remark}
\newtheorem{definition}[theorem]{Definition}
\newtheorem*{remark*}{Remark}
\newtheorem{question}[theorem]{Question}
\newtheorem*{definition*}{Definition}
\newtheorem*{example*}{Example}

\newtheorem{facts}[theorem]{Facts}

\newtheoremstyle{named}{}{}{\itshape}{}{\bfseries}{.}{.5em}{\thmnote{#3}}
\theoremstyle{named}

 \newcommand{\BQ}{\mathbb Q}

 \newcommand{\BA}{\mathbb A}
\newcommand{\BP}{\mathbb P} \newcommand{\BG}{\mathbb G}

\newcommand{\CC}{\mathcal C}

\newcommand{\CM}{\mathcal M} 
\newcommand{\CO}{\mathcal O}

\newcommand{\CY}{\mathcal Y}

\newcommand\smvee{\raise0.3ex\hbox{$\scriptscriptstyle\vee$}}

\DeclareMathOperator{\Spec}{Spec}

\newcommand{\comment}[1]{}

\DeclareSymbolFont{greekletters}{OML}{cmr}{m}{it}
\DeclareMathSymbol{\vsigma}{\mathalpha}{greekletters}{"26}

\title{A higher-dimensional valuative criterion for proper tame stacks via log geometry}

\author{Sara Mehidi}
\address{Mathematisches Institut, Heinrich Heine Universit\"at D\"usseldorf, Universit\"atsstr. 1, Geb\"aude 25.22.03.61, 40225 D\"usseldorf, Germany}
\email{sara.mehidi@hhu.de}

\begin{document}

\begin{abstract}
    We establish a higher-dimensional analogue of the arithmetic valuative criterion of properness of Bresciani-Vistoli for proper tame algebraic stacks. Let $X$ be a log regular log scheme with open of triviality $U$, and let $\CY$ be a proper tame algebraic stack with coarse moduli space $Y$. We show that a morphism $U \to \CY$ extends to a representable morphism from a root stack of $X$, in the sense of Borne-Vistoli, if and only if the induced morphism $U \to Y$ extends to the underlying scheme $\underline X$. Moreover, the root stack is uniquely determined, and the extension is unique up to a unique $2$-isomorphism. The proof combines our previous work on logarithmic flat purity with an equivalence, established here, between logarithmic torsors under finite flat group schemes and fppf torsors with scheme total space over root stacks. As further applications, we give a non-abelian analogue of the criterion of \cite{BB} for the existence of torsors with prescribed ramification, in terms of weights of essentially finite parabolic vector bundles. Finally, we prove a local-to-global criterion for good reduction of families of curves of genus $g \geq 2$ via root stacks.
\end{abstract}
\maketitle
\setcounter{tocdepth}{2}
\tableofcontents

\addtocontents{toc}{\protect\setcounter{tocdepth}{1}}
\section{Introduction}
Let $R$ be a discrete valuation ring with fraction field $K$. The valuative criterion of properness asserts that a $K$-point of a proper $R$-scheme extends uniquely to an $R$-point. However, for a proper algebraic stack, it may be necessary to pass to a finite extension of $K$. This is already the case for the classifying stack $\mathcal{B}G$ of a finite flat group scheme $G$ over $R$. Indeed, a $K$-point of $\mathcal{B}G$ amounts to an fppf $G$-torsor over $K$, which need not extend to an fppf $G$-torsor over $R$, as shown in the following example.

\begin{example}\label{intr_eg}
    The restriction map 
    \[H^1_{\mathrm{fppf}}(\Spec R,\mu_2)\simeq R^{\times}/R^{\times 2} \longrightarrow H^1_{\mathrm{fppf}}(\Spec K,\mu_2)\simeq K^{\times}/K^{\times 2}\]
is not surjective. Indeed, if $\pi$ is a uniformizer of $R$, its class in $K^{\times}/K^{\times 2}$ does not lie in the image of the morphism. Thus, the fppf $\mu_2$-torsor over $K$ given by $z^2=\pi$ admits no extension to an fppf $\mu_2$-torsor over $R$.
\end{example}
Nevertheless, the torsor in Example \ref{intr_eg} can be extended without enlarging $K$, provided that we allow stacky structure at the closed point of $\Spec R$. Indeed, over $R$, the same equation defines a ramified cover
\begin{equation}\label{log_torsor}
    Y:=\Spec (R[z]/(z^2-\pi)) \longrightarrow \Spec R.
\end{equation}
The quotient stack $[Y/\mu_2]$ is canonically isomorphic to $~\sqrt[]{\Spec R}$, where the second root stack is taken along the closed point. Hence, the morphism above factors as
\[Y \to \sqrt[]{\Spec R} \to \Spec R\]
where the first morphism is an fppf $\mu_2$-torsor. In other words, the classifying morphism $\Spec K \to \mathcal{B}\mu_2$ extends to a representable morphism $\sqrt[]{\Spec R} \to \mathcal{B}\mu_2$, although it does not extend to $\Spec R$.

The algebraic stack $\mathcal{B}\mu_2$ is a proper tame algebraic stack \cite{AbrOV} and Bresciani-Vistoli \cite{root} established an arithmetic valuative criterion of properness for proper tame stacks. Namely, given a proper tame algebraic stack $\CY$ over $R$ and a $K$-point of $\CY$, there exists a unique integer $n \geq 1$ such that this point extends to a representable morphism 
\[\sqrt[n]{\Spec R} \to \CY.\]

In this paper, we show that this is an instance of a more general phenomenon in higher dimensions. To motivate our approach, let $X$ be a regular variety and $D=\sum_{i=1}^nD_i$ a simple normal crossings divisor on $X$ with complement $U$. Given a morphism $U \to \CY$ to a proper tame stack, applying the arithmetic valuative criterion at the generic point of each $D_i$ yields an integer $n_i \geq 1$ by \cite[Theorem 3.1]{root}. This naturally raises the following question: does taking the $n_i$-th root stack of each $D_i$ yield a representable extension over all of $X$ ?\\

The following examples illustrate the difficulties that arise. Let $X=\BA^2_k$ be the affine plane over a field $k$, let $D$ be the union of the two coordinate axes, and set $U:=X\backslash D=\BG_m^2$.
\begin{enumerate}
    \item The morphism $\BG_m^2 \to \BP^1$ given by $(x,y) \mapsto [x:y]$ does not extend over the origin, despite the properness of $\BP^1$ (cf. Example \ref{eg:non-extend-val}). Since every morphism from a root stack of $\BA^2$ to $\BP^1$ factors through $\BA^2$, taking roots does not resolve this indeterminacy.

    \item Consider the $\mu_2$-torsor over $\BG_m^2$ given by $z^2=xy$. Along each axis, the arithmetic valuative criterion yields $n=2$. Taking the corresponding roots separately in the sense of \cite[Definition 2.2.4]{Cadman}, we obtain an extension of the classifying morphism $\BG_m^2 \to \mathcal{B}\mu_2$ to
    \[\sqrt[2]{(\underline X,D_x)}
    \times_{\underline X}
    \sqrt[2]{(\underline X,D_y)}\simeq [\BA^2_{s,t}/(\mu_2 \times \mu_2) ]\longrightarrow \mathcal{B}\mu_2\]
    where $s^2=x$, $t^2=y$, $z=st$, $D_x=V(x)$ and $D_y=V(y)$. However, this extension fails to be representable at the origin, since the stabilizer $\mu_2 \times \mu_2$ does not embed into $\mu_2$ (cf. Example \ref{eg:stacky}).
\end{enumerate}
\vspace{0.5cm}
In (a), the obstruction already occurs at the level of coarse moduli spaces. In (b), taking a single square root of $D=V(xy)$ yields a representable extension (cf. Example \ref{eg:rep_root}). The resulting root stack agrees with the one constructed in (b) away from the origin, yet their stabilizers at the origin differ. Thus, the ramification indices in codimension one alone do not determine the appropriate root stack. Logarithmic geometry provides a natural framework for encoding the additional information. Indeed, the divisorial log structure induced by $D$ records the local branches of $D$ and their intersections. The root stacks introduced by Borne-Vistoli \cite{BV12} allow us, through a system of denominators (cf. Definition \ref{System_denominators}), to specify which roots to take along the individual branches and how these roots are related at their intersections.\\

Our main result shows that, once we allow such root stacks, the obstruction illustrated in (a) is the only one. Throughout, $X$ is a fine and saturated log scheme with locally noetherian underlying scheme $\underline X$ and $A:=\overline{M}_X=M_X/\CO^{\times}$ is its characteristic sheaf.

\begin{theorem}[Theorem \ref{thm:root-stack-lifting}]\label{TA}
    Let $X$ be a log regular log scheme with open of triviality $U$. Let $\CY$ be a proper tame algebraic stack with coarse moduli space $Y$. Given a morphism $f_U: U \to \CY$, the following conditions are equivalent:
    \begin{enumerate}[(1)]
        \item The induced morphism $U \to Y$ extends to a morphism $\underline {X} \to Y$.
        \item There exists a system of denominators $A \hookrightarrow B$ such that $f_U$ extends to a representable morphism 
        \[F_B:\sqrt[B/A]{X} \to \CY.\]
        Moreover, $B$ is uniquely determined, and $F_B$ is unique up to a unique $2$-isomorphism compatible with the identification over $U$.
    \end{enumerate}
\end{theorem}

In Theorem \ref{thm:root-stack-lifting}, we prove a more general version  of this result in the relative setting of a proper tame morphism of algebraic stacks. Over a discrete valuation ring, the extension condition (1) on the coarse moduli space is automatically satisfied by the usual valuative criterion of properness, and we recover the arithmetic valuative criterion of Bresciani-Vistoli \cite[Theorem 3.1]{root}.\\

We next investigate when the obstruction illustrated in (a) vanishes, leading to the following consequence of Theorem \ref{TA}.

\begin{corollary}[Corollary \ref{cor:no-rational-curves-root-lift}]\label{C2}
Let $\CY$ be a proper tame algebraic stack over a field $k$ whose coarse moduli space $Y$. Assume that no geometric fiber of $Y \to \Spec k$ contains a rational curve. Suppose that $\underline X$ is one of the following:
\begin{enumerate}
    \item A regular integral scheme of finite type over $k$ with a simple normal crossings divisor $D$.
    \item A split normal toric variety over $k$ with toric boundary $D$.
\end{enumerate}
Endow $\underline X$ with the log structure induced by $D$ and set $U:=\underline X\backslash D$. Then every $k$-morphism $U \to \CY$ extends to a representable morphism
    \[F_B: \sqrt[B/A]{X} \to \CY,\]
 uniquely in the sense of Theorem \ref{TA}.    
\end{corollary}

Again, we prove this result more generally for a proper tame morphism of algebraic stacks (cf. Corollary \ref{cor:no-rational-curves-root-lift}).

 \subsection{Strategy of proof}
 Building on work of Talpo-Vistoli \cite{TalpoV}, we showed in \cite{Mehidi26} that Kummer log flat (klf) torsors on $X$ correspond to fppf torsors on the infinite root stack $\sqrt[\infty]{X}$. When $\underline X$ is quasi-compact and quasi-separated, these descend to finite root stacks, possibly with stacky total space. Our introductory Example \ref{intr_eg} suggests a more precise correspondence. Indeed, endowing $Y$ and $\Spec R$ with the divisorial log structures induced by their respective closed points turns the ramified cover (\ref{log_torsor}) into a klf $\mu_2$-torsor. On the other hand, we have seen that $Y$ is itself an fppf $\mu_2$-torsor over $~\sqrt[]{\Spec R}$. The first ingredient in the proof of Theorem \ref{TA} is a generalization of this observation.

\begin{theorem}[Theorems \ref{T1}, \ref{thm:T2} and Corollary \ref{cor:equivalence}]\label{TC}
   Let $X$ be a log scheme and let $G$ be a finite flat group scheme over $\underline X$. Every klf $G$-torsor $f:Y \to X$ determines a canonical system of denominators $A \hookrightarrow B_f$ and a factorization
   \[\underline Y \to \sqrt[B_f/A]{X} \to  \underline X\]
where the first morphism is an fppf $G$-torsor. In particular, there is an equivalence
\[[\underline Y/G] \simeq \sqrt[B_f/A]{X}.\]
Moreover, this construction induces an equivalence of groupoids
\[\mathrm{Tors}_{\mathrm{klf}}(X,G) \simeq \coprod_{A \subseteq B \subseteq A_{\BQ}}\mathrm{Tors}_{\mathrm{fppf}}^{\mathrm{sch}}(\sqrt[B/A]{X},G),\]
where the left-hand side denotes the groupoid of klf $G$-torsors on $X$, and the right-hand side denotes the groupoid of fppf $G$-torsors with scheme total space over root stacks of $X$, as $B$ ranges over all systems of denominators of $A$.
\end{theorem}

It was proved in \cite[Corollary 3.14]{GillibertTame} that for any $G$-torsor $f:Y \to X$, the quotient stack $[\underline Y/G]$ is tame with coarse moduli space $\underline X$. Theorem \ref{TC} refines their result by identifying this quotient with a root stack of $X$ whose system of denominators is uniquely determined by $f$. Combining Theorem \ref{TC} with logarithmic flat purity \cite[Theorem 3.13]{Mehidi26} yields Theorem \ref{TA} for classifying stacks of finite flat linearly reductive group schemes. The general case relies on the fact that, \'etale locally on their coarse moduli spaces, tame stacks are quotient stacks by such group schemes \cite[Theorem 3.2]{AbrOV}.
\vspace{0.5cm}

\begin{corollary}[Corollaries \ref{cor:extension-torsors}, \ref{cor:rank} and Remark \ref{fppf_ext_on-fppf}]\label{CD}
Let $X$ be a log regular log scheme with open of triviality $U$ and let $G$ be a finite flat linearly reductive group scheme over $\underline X$. Then every fppf $G$-torsor $P_U \to U$ extends, for a unique system of denominators $A \hookrightarrow B$, to an fppf $G$-torsor $P \to \sqrt[B/A]{X}$ with scheme total space, uniquely up to a unique isomorphism restricting to the identity on $P_U$.\\
Furthermore, if $G$ has rank $N$, then $B \subseteq \frac{1}{N}A$. In particular, all fppf $G$-torsors over $U$ extend to fppf $G$-torsors over the same root stack $\sqrt[N]{X}$, with possibly stacky total space.    
\end{corollary}

We also show that linear reductivity is necessary for logarithmic flat purity and hence for Corollary \ref{CD}, even over a discrete valuation ring (cf. Corollaries \ref{prop:optimality-log-purity} and \ref{cor:torsors-over-root-stacks-of-a-trait}). This yields a converse to the arithmetic valuative criterion for proper algebraic stacks with finite inertia (cf. Corollary \ref{cor:valuative-criterion-for-tameness}).\\

We now present two further applications of Theorem \ref{TC}.
\subsection{Tame covers and essentially finite vector bundles}
Biswas-Borne give an existence criterion for tamely ramified abelian torsors with prescribed ramification indices along a simple normal crossings divisor \cite[Theorem 2.8]{BB}. Their criterion, expressed in terms of the weights of essentially finite parabolic bundles with abelian monodromy, was extended in \cite{Ahlqvist} to more general ramification data in the abelian setting.

As pointed out in \cite[Remark 2.9(3)]{BB}, their criterion is unlikely to extend to the non-abelian setting with their definition of tame ramification. Moreover, as illustrated in (b), ramification indices alone may fail to capture the ramification behavior in higher codimension. This motivates the following logarithmic formulation of the question:

\begin{question}
    Let $X$ be a log scheme over a field $k$. Given a system of denominators $A \hookrightarrow B$, do there exist a finite $k$-group scheme $G$ and a logarithmic $G$-torsor $f:Y \to X$ such that $B_f=B$?
\end{question}

By Theorem \ref{TC}, this amounts to asking whether $\sqrt[B/A]{X}$ admits an fppf torsor under some finite $k$-group scheme with scheme total space. Our answer provides a non-abelian analogue of the existence criterion of \cite{BB}.

\begin{theorem}[Theorem \ref{thm:weights}]
   Let $X$ be a proper, geometrically connected and log smooth log scheme over a field $k$, with $\Spec k$ endowed with the trivial log structure. Let $A \hookrightarrow B$ be a system of denominators on $X$. The following conditions are equivalent:
   \begin{enumerate}[(1)]
       \item There exist a finite $k$-group scheme $G$ and a klf $G$-torsor $f:Y \to X$ such that $B_f=B$.
       \item At every geometric point $x$ of $X$, each weight $\lambda \in B_x^{\mathrm{gp}}/A_x^{\mathrm{gp}}$ occurs as a weight of some essentially finite parabolic vector bundle of denominator $B$.
   \end{enumerate}
\end{theorem}

\subsection{Good reduction of curves and root stacks}
Given a smooth proper family of curves over $U$, we ask whether good reduction can be achieved over the entire boundary by passing to a suitable root stack of $X$. We show that it is sufficient to check whether good reduction can be achieved locally in codimension one after finite tame extensions.

\begin{theorem}[Theorem \ref{thm:simultaneous-good-reduction}]
    Let $X$ be a log regular log scheme with open of triviality $U$. Let $C_U \to U$ be a smooth proper family of geometrically connected curves of genus $g \geq 2$. The following conditions are equivalent:
\begin{enumerate}[(1)]
    \item For every codimension-one point $x \in \underline X\backslash U$, the base change of $C_U$ to $\mathrm{Frac}(\CO_{\underline X,x}^{sh})$ acquires good reduction after a finite tamely ramified extension.
    \item The classifying morphism $U \to \CM_g$ of $C_U$ extends to a representable morphism
    \[\sqrt[B/A]{X} \to \CM_g\]
    for a system of denominators $A \hookrightarrow B$. 
\end{enumerate}  
   Moreover, $B$ and the extension are unique in the sense of Theorem \ref{TA}.
\end{theorem}

\section*{Acknowledgements}

The author is deeply grateful to Niels Borne for his invaluable help and the many stimulating mathematical discussions on this problem. She also thanks Sylvain Brochard for drawing her attention to a possible connection between her earlier work on logarithmic torsors and the main result of \cite{root}, and Enhao Feng for a fruitful discussion concerning Section \ref{Good_red}. Part of this work was carried out during a visit to the Laboratoire Paul Painlev\'e in Lille in 2025 and the author warmly thanks the department for the hospitality. This work was partially supported by the NWO Vidi grant VI.Vidi.213.019. All ideas, statements and proofs in this paper are from the author.

\addtocontents{toc}{\protect\setcounter{tocdepth}{2}}

\section{Background}
We refer to \cite{Ogus,Kato21} for background on log geometry. We recall only a few notions needed to construct root stacks as they are defined in \cite{BV12}. 
\subsection{Log structures}
Throughout, we write $X=(\underline X,M_X)$ for a fine and saturated (fs) \textit{log scheme} where $\underline X$ is a scheme and $M_X$ is a fine and saturated \textit{log structure} on $\underline X$. The log structure consists of a sheaf of commutative monoids $M_X$ on the small \'etale site of $\underline X$, and a homomorphism $\alpha_X: M_X\to\mathcal O_{\underline X}$, where the target is viewed as a multiplicative monoid. The restriction of $\alpha_X$ to $\alpha_X^{-1}(\mathcal O_{\underline X}^\times)$ is an isomorphism onto $\mathcal O_{\underline X}^\times$. 

The log structure $M_X$ is \textit{fine} if it is \textit{coherent} and \textit{integral}. It is coherent if every geometric point of $\underline X$ has an \'etale neighbourhood $T\to\underline X$ on which there are a finitely generated monoid $P$ and a map $c: P_T\to M_X|_T$ that induces an isomorphism $(P)^a\xrightarrow{\sim}M_X|_T$. Here $P_T$ is the constant sheaf with value $P$, and $(P)^a$ is the log structure associated to the composite $P_T \xrightarrow{c} M_X|_T \xrightarrow{\alpha_X|_T}\mathcal O_T$.
We call $c$ a \textit{Kato chart} for $M_X|_T$.\\

The log structure is \textit{quasi-integral} if $\mathcal O_{\underline X}^{\times}\simeq \alpha_{  X}^{-1}(\mathcal{O}_{\underline X}^{\times})$ acts freely on $M_X$. It is integral if the geometric stalks of $M_X$ are integral, i.e. $M_{X,x} \to M_{X,x}^{\mathrm{gp}}$ is injective for every geometric point $x \in X$. Finally, it is \textit{saturated} if the geometric stalks $M_{X,x}$ are saturated monoids. For an fs log scheme $X$, one can choose Kato charts \'etale locally given by fine (finitely generated and integral) saturated monoids.\\

We set $\overline M_X=M_X/\mathcal O_{\underline X}^{\times}$ and denote by $U\subseteq\underline X$ the locus where $\overline M_X=0$. It is called the open of triviality: it is always open and can be empty. We write
\[(\overline M_X)_{\mathbb Q}= \bigcup_{n\geq 1}\frac{1}{n}\overline M_X \subseteq \overline M_X^{\mathrm{gp}}\otimes_{\mathbb Z}\mathbb Q,
\]
with the union taken in the category of sheaves of monoids.
\begin{example}
    The affine line $\mathbb{A}^1_k$ over a field $k$ can be viewed as a log scheme with the log structure induced by the divisor $x=0$. The dense torus $\mathbb G_m$ is the open of triviality. The closed immersion $V(x):=\Spec k \hookrightarrow \mathbb{A}^1_k$ corresponds to the inclusion of the origin: the log structure at the origin, which is the pullback of the log structure on $\mathbb{A}^1_k$ via this map, has empty trivial locus.
\end{example}

\subsection{Systems of denominators and root stacks}\label{sys_deno}
Let $B$ be a \textit{coherent sheaf} of monoids with fs geometric stalks on the small \'etale site of $\underline X$ \cite[Definition 3.13]{BV12}. By this we mean that:
\begin{itemize}
    \item $B$ is sharp, i.e. its geometric stalks have only the identity as their invertible element.
    \item Every geometric point of $\underline X$ admits an \'etale neighbourhood $T \to \underline X$ and a homomorphism $P \to B(T)$ from an fs monoid $P$ inducing an isomorphism  
\[
 P_T/\ker(P_T\to B|_T)\xrightarrow{\sim}B|_T.
\]
The quotient is taken in the category of sheaves of monoids.
\end{itemize}
The homomorphism $P \to B(T)$ is called a \textit{chart} for the sheaf of monoids $B$ over $T$ \cite[Definition 3.12 and Proposition 3.14]{BV12}.
\begin{example}
    $\overline{M}_X$ is a coherent sheaf on the small \'etale site of $\underline X$.
\end{example}

There is an equivalent way of defining the logarithmic structure through a Deligne-Faltings structure. Write $\mathrm{Div}_{\underline X}$ for the stack on the small \'etale site of $\underline X$ whose objects over an \'etale $\underline X$-scheme $T$ are pairs $(\mathcal L,s)$, with $\mathcal L$ a line bundle on $T$ and $s\in\Gamma(T,\mathcal L)$. Its morphisms are isomorphisms of line bundles preserving the sections.

\begin{definition}[DF structure]\cite[Definitions 3.1 and 3.20]{BV12}\cite[Definition 2.15]{TalpoV}
\textit{A Deligne-Faltings structure} (or simply a DF structure) on $\underline X$ is a pair $(A,L)$, where $A$ is a sheaf of commutative monoids on the small \'etale site of $\underline X$ and $L: A\to\mathrm{Div}_{\underline X}$ is a symmetric monoidal functor with trivial kernel. This means that, for every \'etale $T\to\underline X$ and every $a\in A(T)$,
\[
L(a)\simeq(\mathcal O_T,1)~~~~\Longrightarrow~~~~ a=0.
\]  
A morphism of DF structures $(A,L)\to(A',L')$ on $\underline X$ is a pair $(\varphi,\Phi)$, where $\varphi: A\to A'$ is a morphism of sheaves of monoids and $\Phi: L\xrightarrow{\sim}L'\circ\varphi$ is a symmetric monoidal natural isomorphism. The DF structure $(A,L)$ is said to be coherent (resp. fs) if $A$ is coherent as a sheaf of monoids (resp. $A$ is coherent and has fs geometric stalks).
\end{definition}

\begin{theorem}\cite[Theorem 3.6]{BV12}\label{DF=log}
 The category of DF structures on $\underline X$ is equivalent to the category of quasi-integral log structures on $\underline X$.
\end{theorem}
\begin{proof}
    Here, we briefly recall the two constructions. Let $\alpha_X$ be a quasi-integral log structure $\alpha_X: M_X\to\mathcal O_{\underline X}$. Since the action of $\mathcal{O}_{\underline X}^{\times}$ on $M_X$ is free, $\alpha_X$ induces a morphism $L: A:=\overline M_X \to \mathrm{Div}_{\underline X}\simeq [\mathcal O_{\underline X}/\mathcal{O}_{\underline X}^{\times}]$. One can check that $(A,L)$ is a DF structure. Conversely, given a DF structure $(A,L)$, we set $M_X:=A \times_{\mathrm{Div}_{\underline X}} \mathcal O_{\underline X}$. One can check that this defines a (quasi-integral) log structure on $\underline X$ and that the two operations are inverse to each other. 
      
\end{proof}

\begin{prop}\cite[Proposition 3.28]{BV12}
 Let $X$ be a log scheme with associated DF structure $(A,L)$. Then its log structure is fs if and only if $(A,L)$ is fs.  
\end{prop}

\begin{proof} Here, we report how to go from one chart to the other. Let $c: P_T\to M_X|_T$ be a Kato chart with $P$ fs, and let $\beta: P_T\to\mathcal O_T$ be its composite with the structure map. By the chart condition,
\[
M_X|_T\simeq P_T\oplus_{\beta^{-1}(\mathcal O_T^\times)}\mathcal O_T^\times.
\]
Quotienting by units gives $A|_T\simeq P_T/\beta^{-1}(\mathcal O_T^\times)$. Hence the composite $\bar c: P\to M_X(T)\to A(T)$ is a chart for the DF structure $(A,L)$ over $T$.\\
For the converse,  we assume that $\bar c: P\to A(T)$ is a chart for the DF structure $(A,L)$ over $T$, with $P$ fs. Since $A(T)$ is sharp, $\bar c$ factors through $\overline P=P/P^\times$. The group $(\overline P)^{\mathrm{gp}}$ is free abelian since $P$ is fine and saturated. By \cite[Proposition 3.25]{BV12}, the compatible trivializations of the line bundles in the induced functor $\overline P\to\mathrm{Div}(T)$ form a torsor under the split torus $D_T((\overline P)^{\mathrm{gp}})$, the diagonalizable group associated to $(\overline{P})^{\mathrm{gp}}$. Choose such a family on a Zariski open $T'\subseteq T$.

Write $L(\bar c(p))=(\mathcal L_p,s_p)$ and denote the resulting trivializations pulled back along $P\to\overline P$ by $\tau_p: \mathcal L_p|_{T'}\xrightarrow{\sim}\mathcal O_{T'}$. These give a homomorphism $c: P_{T'}\to M_X|_{T'}$ (which is a Kato chart) and its composite $\beta: P_{T'}\to\mathcal O_{T'}$ with the structure map, given by
\[
c(p)=(\bar c(p)|_{T'},\tau_p),~~~~\beta(p)=\tau_p(s_p|_{T'}).
\]

\end{proof}

\begin{definition}[System of denominators]\cite[Definition 4.3]{BV12}\label{System_denominators}
Let $(A,L)$ be a coherent DF structure on $\underline X$ such that $A$ has fs geometric stalks. A \textit{system of denominators} for $(A,L)$ is a Kummer inclusion $A\hookrightarrow B$, where $B$ is a coherent sheaf of monoids with fs geometric stalks\footnote{\cite{BV12} work more generally with coherent DF structures and systems of denominators, without requiring the geometric stalks to be fine and saturated.}. This means that, for every geometric point $x$ of $\underline X$, the induced map $A_x\to B_x$ is injective and every element of $B_x$ has a positive multiple in $A_x$. In particular, $B$ can be canonically identified with a subsheaf of $A_{\mathbb Q}$.
\end{definition}

\begin{definition}[Chart]\cite[Definition 4.5]{BV12}  Let $(A,L)$ be a coherent DF structure. Let $T\to\underline X$ be \'etale. A \textit{chart for a system of denominators} $j: A\hookrightarrow B$ over $T$ is a commutative square
\[
\begin{tikzcd}
P \arrow[r, hook, "j_0"] \arrow[d, "c"'] & Q \arrow[d, "d"] \\
A(T) \arrow[r, hook, "j(T)"'] & B(T)
\end{tikzcd}
\]
where $j_0$ is Kummer and the vertical arrows are charts for $A$ and $B$ over $T$, respectively. By \cite[Proposition 4.6]{BV12}, such charts exist \'etale locally on $\underline X$. Moreover, around any geometric point $x$, one may choose $P=A_{x}$ and $Q=B_{x}$.
\end{definition}
\begin{Notation}
    Throughout, we use $f^{-1}$ for the inverse image of sheaves of monoids and $f^{*}$ for pullback of log structures and DF structures.
\end{Notation}

\begin{definition}[Root stack]\cite[Definitions 4.10 and 4.16]{BV12}\label{def:root-stack} Let $(A,L)$ be the DF structure associated to $X$, where $A=\overline M_X$, and let $j: A\hookrightarrow B$ be a system of denominators. For an $\underline X$-scheme $t: T\to\underline X$, write $t^{*}L: t^{-1}A\to\mathrm{Div}_T$ for the functor obtained by pulling back the line bundles and their sections along $t$.

The \textit{root stack} $\sqrt[B/A]{X}$ is the category fibered in groupoids over the category of $\underline X$-schemes defined as follows. An object of $\sqrt[B/A]{X}(T)$ is a pair $(N,\eta)$, where
\[N: t^{-1}B\longrightarrow\mathrm{Div}_T ~~~~\text{and}~~~~\eta: t^{*}L\xrightarrow{\sim}N\circ t^{-1}j\]
are a symmetric monoidal functor and a monoidal natural isomorphism, respectively. An arrow $(N,\eta)\to(N',\eta')$ is a monoidal isomorphism $\theta: N\xrightarrow{\sim}N'$ satisfying $\eta'=(\theta\circ t^{-1}j)\circ\eta$. For a morphism $h: T'\to T$ of $\underline X$-schemes, the pullback functor sends $(N,\eta)$ to $(h^*N,h^*\eta)$ and an arrow $\theta$ to $h^*\theta$, by pullback of line bundles, sections, and isomorphisms.
\end{definition}

\begin{theorem}\label{local_desc_R_B}
The root stack $\sqrt[B/A]{X}$ is an algebraic stack, tame in the sense of \cite[Definition 3.1]{AbrOV}. Its structure morphism $\pi_B: \sqrt[B/A]{X}\to\underline X$ is finite, and of finite presentation.\\
\'Etale locally on $\underline X$, choose a chart $P\hookrightarrow Q$ for $A\hookrightarrow B$ over an \'etale neighbourhood $T\to\underline X$. Then
\[
    \sqrt[B/A]{X}\times_{\underline X}T\simeq T\times_{A_P}A_Q,
\]
where $A_P=[\Spec \mathbb Z[P]/\Spec \mathbb Z[P^{\mathrm{gp}}]]$ and similarly for $A_Q$.\\
After possibly shrinking $T$, the chart $P_T\to A|_T$ lifts to a Kato chart $P_T\to M_X|_T$. Upon choosing such a lift, we obtain an equivalence
\[
    \sqrt[B/A]{X}\times_{\underline X}T\simeq[V/H],
\]
where
\[
    V=T\times_{\Spec\mathbb Z[P]}   \Spec\mathbb Z[Q],~~~~ H=D_T(Q^{\mathrm{gp}}/P^{\mathrm{gp}}).
\]
The action of $H$ on $V$ is induced by the grading assigning to each monomial $z^q$ the class of $q$ in $Q^{\mathrm{gp}}/P^{\mathrm{gp}}$.
\end{theorem}

\begin{proof}
    The first part is \cite[Proposition 4.19]{BV12}. For the local description of $\sqrt[B/A]{X}$, it follows from \cite[Propositions 4.13 and 4.18]{BV12}\cite[p. 34]{Talpo}.  The last statement follows from \cite[proof of Proposition 4.19]{BV12} \cite[p. 34]{Talpo}.
\end{proof}

\begin{example} Let $X$ be an fs log scheme and set $A:=\overline{M}_X$. For $n\geq 1$, we have a Kummer map $A \hookrightarrow A_n:=\frac{1}{n}A$, giving the \textit{$n$-th root stack}
\[\sqrt[n]{X}:=\sqrt[A_n/A]{X}.\]

For the affine line $\underline X=\BA^1_k=\{Spec k[x]$ over a field $k$, with the divisorial log structure at $x=0$, the denominator has chart $\mathbb N\hookrightarrow\frac{1}{n}\mathbb N$. The quotient presentation gives
\[\sqrt[n]{X}\simeq[\Spec k[z]/\mu_n],~~~~ x=z^n,\]
where $\mu_n$ acts by scaling $z$ \cite[Propositions 4.13 and 4.18]{BV12}. Equivalently, over $t: T\to\underline X$, an object is a line bundle with section $(\mathcal M,s)$ equipped with an isomorphism $(\mathcal M^{\otimes n},s^{\otimes n})\xrightarrow{\sim}(\mathcal O_T,t^*x)$.
\end{example}
\begin{remark}\label{rem:tautological-log-structure}
The root stack $\pi:\sqrt[B/A]{X}\to\underline X$ carries a tautological DF structure
\[
    \pi^{-1}B\longrightarrow\mathrm{Div}_{\sqrt[B/A]{X}}
\]
\cite[Remark 4.17]{BV12}. We denote by $M_{\sqrt[B/A]{X}}$ the associated log structure, called the \textit{tautological log structure} in \cite{Talpo}. In particular,
\[
    \overline M_{\sqrt[B/A]{X}}\simeq\pi^{-1}B.
\]
Thus, by Theorem \ref{DF=log} and smooth descent, $\sqrt[B/A]{X}$ is a logarithmic stack in the sense of \cite{Olsson2003-Log}.
\end{remark}

\begin{remark} Let $\underline X$ be a regular scheme and let $D=\sum_{i=1}^r D_i$ be a simple normal crossings divisor on $\underline X$. Endow $\underline X$ with the divisorial log structure induced by $D$. Since this log structure remembers the individual branches of $D$, we have a canonical equivalence
\[
    \sqrt[\frac{1}{n}A/A]{X}\simeq\sqrt[n]{(\underline X,D_1)}\times_{\underline X}\cdots\times_{\underline X}\sqrt[n]{(\underline X,D_r)},
\]
where the right-hand side is the root stack obtained by taking $n$-th roots of the irreducible components of $D$ separately \cite[Definition 2.2.4]{Cadman}.  
\end{remark}

\subsection{Infinite root stack} Let $X$ be an fs log scheme. For an integer $n\geq 1$, set $A_n:=\frac{1}{n}A$. If $n$ divides $m$, the inclusion $A_n\subseteq A_m$ induces a transition morphism $\sqrt[m]{X}\to\sqrt[n]{X}$ by restriction of roots.

The \textit{infinite root stack} $\sqrt[\infty]{X}$ is the stack of roots associated to the inclusion $A\hookrightarrow A_{\mathbb Q}$ \cite[Definition 3.3]{TalpoV}. Thus, for an $\underline X$-scheme $t: T\to\underline X$, an object of $\sqrt[\infty]{X}(T)$ is a symmetric monoidal functor $N: t^{-1}A_{\mathbb Q}\to\mathrm{Div}_T$ together with a monoidal isomorphism $t^*L\xrightarrow{\sim}N|_{t^{-1}A}$. The arrows are defined as in Definition \ref{def:root-stack}. Since $A_{\mathbb Q}$ is the sheaf-theoretic union of the $A_n$, restriction gives a canonical equivalence
\[
\sqrt[\infty]{X}\simeq\varprojlim_n\sqrt[n]{X},
\]
where the limit is the $2$-limit over the positive integers ordered by divisibility \cite[Proposition 3.5]{TalpoV}.

Every system of denominators $A\subseteq B\subseteq A_{\mathbb Q}$ gives a restriction morphism $\sqrt[\infty]{X}\to\sqrt[B/A]{X}$. If $\underline X$ is quasi-compact, this morphism factors through $\sqrt[n]{X}$ for some $n$. Indeed, on a chart $P\hookrightarrow Q$ for $A\hookrightarrow B$, the Kummer condition and finite generation of $Q$ give an integer $n$ with $nQ\subseteq P$. A common multiple for a finite family of chart neighbourhoods covering $\underline X$ then gives $B\subseteq A_n$. Thus the $A_n$ are cofinal among the systems of denominators in this case \cite[Proposition 4.6]{BV12}\cite[Remark 3.6]{TalpoV}.

On an \'etale neighbourhood $T\to\underline X$ with a sharp fs Kato chart $P$, set $P_{\mathbb Q}=\bigcup_{n\geq1}\frac{1}{n}P$. By \cite[Corollary 3.13]{TalpoV}, there is a local presentation
\[
\sqrt[\infty]{X}\times_{\underline X}T \simeq [V_\infty/H_\infty],
\]
where
\[
V_\infty=T\times_{\Spec\mathbb Z[P]} \Spec\mathbb Z[P_{\mathbb Q}],~~~~ H_\infty=D_T(P_{\mathbb Q}^{\mathrm{gp}}/P^{\mathrm{gp}}).
\]
Over the triviality locus $U$, the projection $\sqrt[\infty]{X}\times_{\underline X}U\to U$ is an equivalence. Finally, \cite[Theorem 6.16]{TalpoV} identifies the Kummer log flat topos of $X$ with the topos of the small fppf site of $\sqrt[\infty]{X}$.

\subsection{Logarithmic flat purity} We fix in this subsection an fs log scheme $X$ such that $\underline X$ is locally noetherian. We denote by $U \subset \underline X$ the open of triviality of the log structure. Let $G$ be a finite flat group scheme over $\underline X$. We view $G$ as a log scheme over $X$ by pulling back the log structure of $X$. We refer to \cite{Kato21} for the Kummer log flat/\'etale topology.

\begin{definition} A klf $G$-torsor (or log $G$-torsor) over $X$ is a $G$-torsor for the Kummer log flat topology on fs log schemes over $X$. By \cite[Theorem 2.1]{GillibertTame}, any such torsor is representable by an fs log scheme $Y$ endowed with a surjective klf morphism $Y\to X$ and a $G$-action satisfying
\[
    Y\times_X G \xrightarrow{\sim} Y\times_X^{fs}Y, ~~~~ (y,g)\mapsto (y,yg),
\]
where $\times_X^{fs}$ denotes the fiber product of fs log schemes \cite{Ogus}. We write $\mathrm{Tors}_{\mathrm{klf}}(X,G)$ for the groupoid of klf $G$-torsors over $X$.
\end{definition}

\begin{facts}\label{fact:(ii)}
\begin{enumerate}[\label=(\roman*)]
\item  Over $U \subset \underline X$, the restriction is an ordinary fppf $G$-torsor.
\item The underlying morphism of schemes $\underline Y \to \underline X$ is finite  \cite[Theorem 2.1]{GillibertTame}.
\item The geometric stabilizers of the action on $\underline Y$ are diagonalizable, and $[\underline Y/G]$ is tame with coarse moduli space $\underline X$ \cite[Proposition 3.2 and Corollary 3.4]{GillibertTame}.
\end{enumerate}    
\end{facts}

\begin{example}
    \begin{enumerate}[\label=(\roman*)]
        \item Let $f:\underline T\to\underline X$ be an fppf $G$-torsor. Giving $\underline T$ the pullback log structure $f^*M_X$ makes   $(\underline T,f^*M_X)\to X$ a \textit{strict} klf $G$-torsor.
        \item Suppose that $X$ is log regular. Examples include regular schemes with the trivial log structure or the divisorial log structure of a normal crossings divisor, and normal toric varieties with their toric log structures. Assume that $G$ is a finite constant group scheme and let $T_U\to U$ be a $G$-torsor that is tamely ramified at the codimension-one points of  $\underline X$ lying in $\underline X\backslash U$. Let $\underline T$ be the normalization of $\underline X$ in $T_U$, and give it the log structure associated with the open $T_U\hookrightarrow\underline T$ \cite[\S 7.3(d)]{illusie2002overview}. By logarithmic purity \cite[Theorem 3.3]{Mochizuki99},\cite[Theorem 7.6]{illusie2002overview}, the resulting morphism $T\to X$ is a finite Kummer log \'etale cover, and even a Kummer log \'etale $G$-torsor. 
    \end{enumerate}
\end{example}

\begin{theorem}[Log flat purity]{\cite[Theorem 3.13]{Mehidi26}}\label{log_purity} Let $X$ be log regular with open of triviality $U$, and let $G$ be a finite flat linearly reductive group scheme over $\underline X$. Restriction induces an equivalence of groupoids
\[
    \mathrm{Tors}_{\mathrm{klf}}(X,G) \xrightarrow{\sim} \mathrm{Tors}_{\mathrm{fppf}}(U,G).
\]
\end{theorem}

In particular, every fppf $G$-torsor over $U$ extends to a log $G$-torsor on $X$, uniquely up to a unique isomorphism compatible with the specified identification over $U$.

\begin{theorem}\cite[Theorem 4.7 and Proposition 4.8]{Mehidi26}\label{comparison_stacky} Let $X$ be an fs log scheme and let $G$ be a finite flat group scheme over $\underline X$. There is an equivalence of groupoids
\[
    \mathrm{Tors}_{\mathrm{klf}}(X,G) \simeq\mathrm{Tors}_{\mathrm{fppf}}(\sqrt[\infty]{X},G).
\]
Suppose furthermore that $\underline X$ is quasi-compact and quasi-separated. Every fppf $G$-torsor on $\sqrt[\infty]{X}$ is the pullback of an fppf $G$-torsor on $\sqrt[n]{X}$ for some $n\geq 1$. In particular, if $X$ is log regular and $G$ is linearly reductive, every fppf $G$-torsor over $U$, the open of triviality of $X$, extends to an fppf $G$-torsor on $\sqrt[n]{X}$, for some integer $n$.
\end{theorem}

\begin{example}\label{eg:stacky}
Let $k$ be a field, and endow $\underline X=\mathbb A^2_{x,y}$ with the divisorial log structure associated to the divisor $D$ defined by $xy=0$. Set
\[
    P=\mathbb N^2,~~~~ Q=P+\mathbb N\left(\tfrac12,\tfrac12\right).
\]
The Kummer inclusion $P\hookrightarrow Q$ induces a morphism of log schemes $f:Y\to X$, where
\[
    \underline Y=\Spec k[Q]\simeq\Spec k[x,y,z]/(z^2-xy)
\]
and the log structure on $Y$ is given by the chart $Q\to k[Q]$. The morphism $f$ is a klf $\mu_2$-torsor, with $\mu_2$ acting by $z\mapsto\lambda z$.

Consider the root stack of $X$, obtained by taking square roots of the two irreducible components of $D$ separately. We have
\[
    \sqrt[2]{X}\simeq[\mathbb A^2_{s,t}/(\mu_2\times\mu_2)],~~~~ x=s^2,~~~~ y=t^2.
\]
Since a choice of square roots of $x$ and $y$ determines a square root of their product, we obtain a natural morphism of algebraic stacks
\[
    \sqrt[2]{X}\longrightarrow[\underline Y/\mu_2]
\]
induced by $z=st$ and the homomorphism
\[
    \mu_2\times\mu_2\longrightarrow\mu_2,~~~~(\lambda,\eta)\mapsto\lambda\eta.
\]
The pullback of the fppf $\mu_2$-torsor $\underline Y\to[\underline Y/\mu_2]$ along this morphism has total space
\[
    \underline Y\times_{[\underline Y/\mu_2]}\sqrt[2]{X}\simeq[\mathbb A^2_{s,t}/K],
\]
where
\[
    K=\ker(\mu_2\times\mu_2\to\mu_2)=\{(\lambda,\lambda^{-1}):\lambda\in\mu_2\}.
\]
Thus, the resulting fppf $\mu_2$-torsor has nontrivial inertia at the origin, since $K\simeq\mu_2$ fixes $(s,t)=(0,0)$. In particular, its total space is not an algebraic space.
\end{example}

\section{Log torsors and torsors on root stacks}\label{log-torsors=torsors on root stacks}
In this section, we establish an equivalence between log torsors on $X$ and fppf torsors with scheme total space over root stacks of $X$, as the system of denominators varies.

\subsection{From a log torsor to a torsor on a root stack}
Let $X$ be an fs log scheme with $\underline X$ locally noetherian, and set $A=\overline M_X$. Let $G$ be a finite flat group scheme over $\underline X$, endowed with the log structure pulled back from $X$. \\

In the comparison of Theorem \ref{comparison_stacky} between log torsors and ordinary fppf torsors on root stacks, the resulting fppf torsors have in general a stacky total space as shown by Example \ref{eg:stacky}. In this section, our goal is to refine the comparison by proving that for every klf torsor $f: Y \to X$, one can find a canonical root stack $\sqrt[B_f/A]{X}$ such that $\underline Y \to \sqrt[B_f/A]{X}$ is an fppf $G$-torsor. This also gives an explicit description of the quotient stack $[\underline Y/G]$, whose tameness was established in \cite[Corollary 3.4]{GillibertTame}.

\begin{theorem}\label{T1} Let $f: Y \to X$ be a klf $G$-torsor. There is a canonical system of denominators
\[
A \hookrightarrow B_f \hookrightarrow A_{\mathbb Q}
\]
and a strict morphism of log algebraic stacks
\[
q : Y \longrightarrow \sqrt[B_f/A]{X}
\]
such that:
\begin{enumerate}
    \item The morphism $f$ factors as $Y \xrightarrow{q} \sqrt[B_f/A]{X}\longrightarrow X$.
    \item The underlying morphism $\underline Y \longrightarrow  \sqrt[B_f/A]{X}$ is an fppf $G$-torsor.
    \item There is an equivalence $[\underline Y/G] \simeq \sqrt[B_f/A]{X}$ over $\underline X$, compatible with the log structure descended from $Y$.
    \item The classifying map $\sqrt[B_f/A]{X} \to \mathcal B_{\underline X}G$ of algebraic stacks corresponding to $q$ is finite and representable.

\end{enumerate}

\end{theorem}

\begin{proof}
The proof relies on Lemmas \ref{B_f} and \ref{Q_x} which we prove immediately afterwards. Let $B:=B_f$ be the system of denominators constructed in Lemma \ref{B_f}. By construction, there is a canonical isomorphism
\[
    \beta:f^{-1}B\xrightarrow{\sim}\overline M_Y
\]
compatible with the characteristic map of $f$. Let $L_Y:\overline M_Y\to\mathrm{Div}_{\underline Y}$ be the DF structure associated with $Y$. The composite
\[
    f^{-1}B\xrightarrow{\beta}\overline M_Y   \xrightarrow{L_Y}\mathrm{Div}_{\underline Y}
\]
together with the monoidal isomorphism induced by $f$ define a morphism $q:Y\to\sqrt[B/A]{X}$ over $X$. By construction, the pullback of the tautological log structure on $\sqrt[B/A]{X}$ via $q$ is $M_Y$, so $q$ is strict. We thus obtain a factorization
    \[f: Y \xrightarrow{q} \sqrt[B/A]{X} \xrightarrow{\pi} X.\]
The morphism $\pi:\sqrt[B/A]{X}\to X$ is a monomorphism of stacks in the category of fs log schemes \cite[Remark 2.2.6.3]{molcho_wise_2022}. Hence the projection
\[
    p:Y\times_{f,X,\pi}^{fs}\sqrt[B/A]{X}\longrightarrow Y
\]
is a monomorphism. As it admits a section given by $(\mathrm{id}_Y,q)$, it is an isomorphism. Consequently, the diagram
\[
\begin{tikzcd}
Y \arrow[r, "\mathrm{id}_Y"] \arrow[d, "q"'] & Y \arrow[d, "f"] \\
\sqrt[B/A]{X}\arrow[r, "\pi"'] & X
\end{tikzcd}
\]
is cartesian. It follows that $q$ is a klf $G$-torsor by base change. Since $q$ is strict, it is an fppf $G$-torsor on the underlying algebraic stacks. We therefore obtain a canonical equivalence
\[
    [\underline Y/G]\simeq \sqrt[B/A]{X}
\]
over $\underline X$, compatible with the log structures by strictness of $q$.\\

Finally, the classifying morphism $\sqrt[B/A]{X}\to \mathcal B_{\underline X}G$ is representable, since its pullback along the fppf cover $\underline X\to \mathcal B_{\underline X}G$ is the morphism $\underline Y\to\underline X$ \cite[\href{https://stacks.math.columbia.edu/tag/04ZP}{Tag 04ZP}]{stacks-project}. It is finite since $\underline f$ is finite and finiteness is fppf local on the target.
\end{proof}

\begin{lemma}\label{B_f} With the notations of Theorem \ref{T1}, there exists a coherent sheaf of monoids $B_f\subseteq A_{\BQ}$ with fs geometric stalks such that the inclusion $A\hookrightarrow B_f$ is Kummer and there is an isomorphism
\[
    f^{-1}B_f\xrightarrow{\sim}\overline M_Y
\]
compatible with the characteristic map $f^{-1}A\to\overline M_Y$. Moreover, $B_f$ is uniquely determined as a subsheaf of $A_{\BQ}$ by these properties.
\end{lemma}

\begin{proof}
Set $C:=\overline{M}_Y$. The morphism $f$ induces $f^{-1} A \to C$. Since $f$ is Kummer, the morphism
    \[ f^{-1}A_{\BQ} \simeq(f^{-1}A)_{\BQ}\xrightarrow{\theta} C_{\BQ}\]
is an isomorphism. Therefore, we obtain an inclusion
\[\iota: C \hookrightarrow C_{\BQ} \xrightarrow{\theta^{-1}} f^{-1}A_{\BQ}.\]

 We define
\[B_f:= A_{\BQ} \times_{f_*f^{-1}A_{\BQ}} f_* C\]
where $A_{\BQ} \to f_*f^{-1}A_{\BQ}$ is the canonical adjunction morphism and $f_*C \to f_*f^{-1}A_{\BQ}$ is the pushforward of $\iota$. In particular, $B_f$ can be viewed as a subsheaf of $A_{\BQ}$. Therefore, the two morphisms
\[A \hookrightarrow A_{\BQ},~~~~\mathrm{and}~~~~A \to f_*C \xrightarrow{f_*\iota}f_*f^{-1}A_{\BQ}\]
induce an inclusion $A \hookrightarrow B_f$. Since $\underline f$ is finite by Fact \ref{fact:(ii)}(ii), taking geometric stalks in the fiber product defining $B_f$ gives
\[
(B_f)_{x}\simeq (A_{\BQ})_{x} \times_{\prod_{ y\mid x}(A_{\BQ})_{x}}\prod_{y\mid x}C_{ y}
\]
by \cite[\href{https://stacks.math.columbia.edu/tag/03QP}{Tag~03QP}]{stacks-project}, where $y$ is a geometric point $y$ of $Y$ above $x$. The first map is the diagonal and the second is $\prod_{ y\mid x}\iota_{ y}$. Since each $\iota_{ y}$ is injective, the first projection identifies this fiber product with the intersection
\[
(B_f)_{ x}=\bigcap_{ y\mid x}\iota_{ y}(C_{ y})\subseteq (A_{\BQ})_{ x}.
\]
By Lemma \ref{Q_x}, the submonoid $\iota_y(C_y)\subseteq(A_{\mathbb Q})_x$ is independent of the choice of $y$ above $x$. Hence
\[
(B_f)_x=\iota_y(C_y)
\]
for every geometric point $y$ above $x$. Thus, the map $A_x\hookrightarrow (B_f)_x$ identifies with the Kummer homomorphism $A_x\hookrightarrow C_y$. It follows that $A\hookrightarrow B_f$ is Kummer and that the canonical morphism $f^{-1}B_f\to C$ (adjoint to the projection $B_f \to f_* C$) is an isomorphism. 

Since $f$ is Kummer log flat and $\underline f$ is locally of finite presentation, $\underline f$ is open by \cite[Proposition 2.5]{Kato21}. Moreover, it is surjective since $f$ is a klf torsor. As $f^{-1}B_f\simeq C$ is coherent, it follows from \cite[Proposition 3.19]{BV12} that $B_f$ is coherent. In addition, the identification $(B_f)_x\simeq C_y$ shows that $B_f$ has sharp fs geometric stalks. 

Finally, suppose that $A \hookrightarrow B'\subseteq A_{\BQ}$ satisfies the same properties as $B_f$ in the statement of the Lemma. For every geometric point $x$ of $X$ and every geometric point $y$ of $Y$ above $x$, the identification $f^{-1}B'\simeq C$ over $f^{-1}A$ yields an isomorphism $\beta_y: B'_x\xrightarrow{\sim} C_y$ over $A_x$. Since the rationalization of $\beta_y$ identifies with $\theta_y$, the composite $\iota_y\circ \beta_y$ is the inclusion $B'_x\hookrightarrow (A_{\BQ})_x$. Hence, 
\[
    B'_x=\iota_y(C_y)=(B_f)_x
\]
as submonoids of $(A_{\BQ})_x$. Since $f$ is surjective, it follows that $B'=B_f$ as subsheaves of $A_{\BQ}$.
\end{proof}

\begin{lemma}\label{Q_x} Keep the notations of the proof of Lemma \ref{B_f}. Fix a geometric point $x$ of $X$. The submonoid
\[
    \iota_y(C_y)\subseteq(A_{\BQ})_x
\]
is independent of the choice of a geometric point $y$ of $Y$ lying over $x$.
\end{lemma}
\begin{proof}
 Let $x:\Spec\Omega\to\underline X$ be a geometric point, where $\Omega$ is algebraically closed, and fix two lifts $y_1,y_2:\Spec\Omega\to\underline Y$ of $x$. Since $\underline X$ is the coarse moduli space of $[\underline Y/G]$ \cite[Corollary 3.4]{GillibertTame}, the two lifts give isomorphic objects in $[\underline Y/G](\Omega)$. Thus there exists
$g\in G_{x}(\Omega)$ such that $y_1g=y_2$.

Let $S$ be the log scheme $(\Spec \Omega, x^*M_X)$. Since $G\to X$ is strict, $g$ defines a logarithmic section of $G\times_X^{fs}S=G \times_X S\to S$. Translation by $g$ is therefore a log automorphism of $Y\times_X^{fs}S$ over $S$. Since $S\to X$ is strict, the projection $Y\times_X^{fs}S\to Y$ is strict as well. This induces an isomorphism
\[
    \tau_g:C_{y_2}\xrightarrow{\sim}C_{y_1}
\]
compatible with the maps from $A_{x}$. Therefore,
\[
    (\tau_g)_{\BQ}\circ\theta_{y_2}=\theta_{y_1}.
\]
Since $\iota_{y_i}$ is the restriction of $\theta_{y_i}^{-1}$ to $C_{y_i}$, we obtain $\iota_{y_1}\circ\tau_g=\iota_{y_2}$. Consequently,
\[
    \iota_{y_1}(C_{ y_1})=\iota_{ y_2}(C_{ y_2})\subseteq (A_{\BQ})_{ x}.
\]
\end{proof}

\begin{corollary}\label{cor:rank} Suppose that $G$ has constant rank $N$ (for example, if $\underline X$ is connected). Then for any klf $G$-torsor $f:Y \to X$, $B_f \subseteq \frac{1}{N}A$. In particular, any klf $G$-torsor induces an fppf $G$-torsor on $\sqrt[N]{X}$ by pullback along the canonical morphism $\sqrt[N]{X} \to \sqrt[B_f/A]{X}$.
\end{corollary}
\begin{proof}
    Let $ y|x$ be geometric points over an algebraically closed field $\Omega$, and set $   P:=A_{x}, Q:=(B_f)_{ x}$. Under the identification $[\underline Y/G]\simeq\sqrt[B_f/A]{X}$, the local description of Theorem \ref{local_desc_R_B} identifies the stabilizer of $y$ with
\[
    I_y\simeq D_\Omega(Q^{\mathrm{gp}}/P^{\mathrm{gp}})\hookrightarrow G_\Omega.
\]
Since $P\hookrightarrow Q$ is Kummer and both monoids are sharp and fs, $P^{\mathrm{gp}}$ and $Q^{\mathrm{gp}}$ are free abelian groups of the same finite rank. In particular, $Q^{\mathrm{gp}}/P^{\mathrm{gp}}$ is finite. Set
\[
d:=\#(Q^{\mathrm{gp}}/P^{\mathrm{gp}})=\mathrm{rk}_\Omega(I_y).
\]
The fppf quotient $G_\Omega/I_y$ is finite, and the morphism $G_\Omega\to G_\Omega/I_y$ is an $I_y$-torsor. Consequently,
\[
    N=d.\mathrm{rk}_\Omega(G_\Omega/I_{y}),
\]
so $d\mid N$. Since $d$ annihilates $Q^{\mathrm{gp}}/P^{\mathrm{gp}}$, we obtain
\[
    NQ\subseteq P^{\mathrm{gp}}.
\]

For any $q\in Q$, the Kummer property provides an integer $m\geq1$ such that $mq\in P$. Therefore
\[
    m(Nq)=N(mq)\in P.
\]
As $Nq\in P^{\mathrm{gp}}$ and $P$ is saturated, it follows that $Nq\in P$. Thus $NQ\subseteq P$. This holds at every geometric point and implies that $B_f \subseteq \frac{1}{N}A$. This induces a morphism of log algebraic stacks 
\[\sqrt[N]{X}\to \sqrt[B_f/A]{X}\]
and by Theorem \ref{T1}, pulling back the fppf $G$-torsor on $\sqrt[B_f/A]{X}$ along that map provides an fppf $G$-torsor over $\sqrt[N]{X}$. Indeed, given that $Y \to \sqrt[B_f/A]{X}$ is strict, we have
\[
Y\times_X^{fs}\sqrt[N]{X} \simeq Y\times_{\sqrt[B_f/A]{X}}^{fs}\sqrt[N]{X}\simeq \underline Y\times_{\sqrt[B_f/A]{X}}\sqrt[N]{X}\]

\end{proof}

\begin{remark}
Corollary \ref{cor:rank} allows us to choose a uniform root index depending only on the rank of $G$,  independently of the klf $G$-torsor. The price to pay for this uniformity is that the resulting fppf $G$-torsor need no longer have scheme total space, as illustrated in Example \ref{eg:stacky}.
\end{remark}

\begin{example}\label{eg:rep_root}
Let us revisit Example \ref{eg:stacky}. The canonical denominator $B_f$ is given by the Kummer chart $P\hookrightarrow Q$. Away from the origin, the systems of denominators $B_f$ and $\frac{1}{2} A$ coincide. At a geometric point over the origin, however,
we have
\[
    (B_f)_{0}=\mathbb N^2+\mathbb N\left(\tfrac12,\tfrac12\right)\subsetneq\tfrac12\mathbb N^2.
\]
By Theorem \ref{T1}, we have an equivalence of underlying algebraic stacks
\[
    \sqrt[B_f/A]{X}\simeq[\underline Y/\mu_2]   \simeq\sqrt[]{(\underline X,D)}
\]
where $D=V(xy)$. Thus, taking a square root of the product $xy$ suffices to obtain an fppf $\mu_2$-torsor
\[
    \underline Y\longrightarrow\sqrt[B_f/A]{X}
\]
whose total space is precisely the original scheme $\underline Y$. 
\end{example}

\begin{corollary}\label{cor:extension-torsors}
Let $X$ be a log regular log scheme and let $U$ be its open of triviality. Let $G$ be a finite flat linearly reductive group scheme over $\underline X$. Then, for every fppf $G$-torsor $P_U\to U$, there exists a unique system of denominators $A\hookrightarrow B$ such that $P_U$ extends to an fppf $G$-torsor
\[
    P\longrightarrow\sqrt[B/A]{X}
\]
with scheme total space. Moreover, this extension is unique up to a unique isomorphism compatible with the identification with $P_U$ over $U$. 
\end{corollary}

\begin{proof}
By \cite[Theorem 3.13]{Mehidi26}, the torsor $P_U\to U$ extends uniquely to a klf $G$-torsor $f:Y\to X$. The assertion follows from Theorem \ref{T1} and Corollary \ref{cor:equivalence} below, taking $B=B_f$.
\end{proof}

\begin{remark}\label{fppf_ext_on-fppf}
Let $Y\to X$ be a Kummer log flat $G$-torsor with canonical denominator $B$. By Theorem \ref{T1}, for any smooth presentation $V\to\sqrt[B/A]{X}$, the morphism
\[
    \underline Y\times_{\sqrt[B/A]{X}}V\longrightarrow V
\]
is an fppf $G$-torsor. One may ask whether the presentation can be chosen such that $V\to\underline X$ is itself for example flat. Note that $V \to \underline X$ is flat if and only if $\sqrt[B/A]{X} \to \underline X$ is flat if and only if $\underline Y \to \underline X$ is flat by \cite[\href{https://stacks.math.columbia.edu/tag/06Q0}{Tag 06Q0}]{stacks-project}. This holds, in particular, whenever the characteristic monoids of $X$ are free \cite[Proposition 2.3]{GillibertTame}, as is the case for a regular scheme endowed with the divisorial log structure associated with a normal crossings divisor. Consequently, under the assumptions of Corollary \ref{cor:extension-torsors}, if the characteristic monoids of $X$ are free, then $P_U$ extends to an fppf $G$-torsor after a finite faithfully flat base change on $\underline X$. 
\end{remark}

\begin{remark}
A related extension result was obtained in \cite[Corollary 6.2]{Jeon25}. Let $R$ be an excellent discrete valuation ring with fraction field $K$, let $C$ be a regular curve over $K$ admitting a regular model $\mathcal C$ over $R$, and let $G$ be a finite flat linearly reductive group scheme over $R$. The author proves that every fppf $G$-torsor over $C$ extends to an fppf $G$-torsor over a regular algebraic stack admitting a proper birational morphism to $\mathcal C$. The construction involves a birational modification followed by taking roots along the irreducible components of a simple normal crossings divisor. As observed in \cite{Jeon25}, the resulting morphism to the target stack need not be representable at the intersections of the boundary components, even when the individual root indices are minimal. Corollary \ref{cor:extension-torsors} applies in arbitrary dimension and characteristic. In particular, whenever $\mathcal C$, endowed with the divisorial log structure induced by its special fiber is log regular (for instance, when it is regular and its special fiber is a normal crossings divisor), no birational modification of $\mathcal C$ is required. Allowing arbitrary systems of denominators yields a canonical root stack over which the extended torsor has scheme total space, or equivalently, its classifying morphism is representable. Although the resulting root stack need not be regular, it is always log regular with respect to its tautological log structure (cf. Lemma \ref{log_reg}).
\end{remark}

\begin{lemma}\label{log_reg}
Let $X$ be a log regular log scheme and let $A\hookrightarrow B$ be a system of denominators. Then $\sqrt[B/A]{X}$, endowed with its tautological log structure, is log regular. In particular, its underlying algebraic stack is normal.
\end{lemma}

\begin{proof}
The assertion is \'etale local on $\underline X$. Choose a Kummer chart $P\hookrightarrow Q$ for $A\hookrightarrow B$ and a lift $P\to M_X$. By Theorem \ref{local_desc_R_B}, we have
\[
    \sqrt[B/A]{X}\simeq\underline X\times_{A_P}A_Q.
\]
By \cite[Corollary 5.24]{Olsson2003-Log}, the natural strict morphism
\[
    \sqrt[B/A]{X}\longrightarrow\mathrm{Log}_X
\]
is representable and \'etale. Let $V\to\sqrt[B/A]{X}$ be a strict smooth atlas. Then the composite $V\to\mathrm{Log}_X$ is smooth. It follows from \cite[Theorem 4.6]{Olsson2003-Log} that $V\to X$ is log smooth. Since $X$ is log regular, so is $V$ \cite[\S 7.3(c)]{illusie2002overview}. In particular, $\underline V$ is normal \cite[\S 7.3(e)]{illusie2002overview}. The assertions follow since $V\to\sqrt[B/A]{X}$ is a strict smooth atlas.
\end{proof}

\subsection{From a torsor on a root stack to a log torsor}
Let $X$ be an fs log scheme with $\underline X$ locally noetherian. Set $A=\overline M_X$. Fix a system of denominators $A\hookrightarrow B\subseteq A_{\mathbb Q}$. Let $G$ be a finite flat group scheme over $\underline X$, endowed with the log structure pulled back from $X$.

\begin{theorem}\label{thm:T2}
Let $p:\underline Y\to\sqrt[B/A]{X}$ be an fppf $G$-torsor with scheme total space. Endow $\underline Y$ with the pullback of the tautological log structure of $\sqrt[B/A]{X}$, and write $Y=(\underline Y,M_Y)$. Then the composite $f:Y\to X$ is a klf $G$-torsor. Moreover, $B_f=B$.
\end{theorem}

\begin{proof}
We first show that $f$ is a klf covering. We work \'etale locally on $\underline X$. Choose a Kummer chart $P\hookrightarrow Q$ by fs monoids for $A\hookrightarrow B$ and a compatible Kato chart $P\to M_X$. Set
\[
    V=\underline X\times_{\Spec\mathbb Z[P]}\Spec\mathbb Z[Q],~~~~   H=D_{\underline X}(Q^{\mathrm{gp}}/P^{\mathrm{gp}}).
\]
Endow $V$ with the log structure induced by $Q$. By Theorem \ref{local_desc_R_B}, we have $\sqrt[B/A]{X}\simeq[V/H]$. Hence $V\to\sqrt[B/A]{X}$ is a strict fppf $H$-torsor. Consider the cartesian diagram
\[
\begin{tikzcd}
W \arrow[r] \arrow[d] & V \arrow[d] \\
Y \arrow[r,"p"'] & \sqrt[B/A]{X}
\end{tikzcd}
\]
Endow $W$ with the pullback log structure of $V$. Both projections are strict, and $W\to Y$ and $W\to V$ are fppf torsors under $H$ and $G$, respectively. The composite $W\to X$ admits the chart $P\hookrightarrow Q$, and the induced morphism of schemes
\[
    \underline W\longrightarrow\underline X\times_{\Spec\mathbb Z[P]}\Spec\mathbb Z[Q]=\underline V
\]
is flat. Since $P^{\mathrm{gp}}\to Q^{\mathrm{gp}}$ is injective and $W\to Y$ is a strict fppf covering, it follows from \cite[\S 1.10]{Kato21} that $f$ is log flat. Moreover, by construction, $\overline M_Y\simeq f^{-1}B$, and for every geometric point $y\in Y$ lying over $x \in X$, the homomorphism $\overline M_{X,x}\longrightarrow\overline M_{Y,y}$ induced by $f$ identifies with $A_x\hookrightarrow B_x$, which is Kummer by assumption. Thus $f$ is Kummer. It is surjective since both $p$ and $\sqrt[B/A]{X}\to X$ are surjective, and its underlying morphism is locally of finite presentation.

It remains to verify the torsor identity. Since $M_Y$ is pulled back from $\sqrt[B/A]{X}$, the $G$-action on $\underline Y$ over $\sqrt[B/A]{X}$ canonically lifts to a logarithmic $G$-action on $Y$ over $X$. As in the proof of Theorem \ref{T1}, the morphism $\sqrt[B/A]{X}\to X$ is a monomorphism of stacks on the category of fs log schemes. Consequently,
\[
    Y\times_X^{fs}Y\simeq Y\times_{\sqrt[B/A]{X}}^{fs}Y.
\]
Since $p$ is strict, the latter fiber product is computed on the underlying algebraic stacks by the ordinary fiber product. The fppf torsor identity for $p$ therefore gives
\[
    Y\times_X^{fs}Y\simeq Y\times_X^{}G.
\]
Hence $f$ is a klf $G$-torsor. Finally, the equality $B_f=B$ follows from the identification $\overline M_Y\simeq f^{-1}B$ and the uniqueness assertion of Lemma \ref{B_f}.
\end{proof}

\begin{corollary}\label{cor:equivalence}
For any fixed system of denominators $A\hookrightarrow B$, the preceding constructions induce a canonical equivalence of groupoids
\[
    \mathrm{Tors}_{\mathrm{klf}}^B(X,G)\simeq    \mathrm{Tors}_{\mathrm{fppf}}^{\mathrm{sch}}    (\sqrt[B/A]{X},G),
\]
where the left-hand side is the groupoid of klf $G$-torsors $f:Y\to X$ with canonical denominator $B_f=B$, and the right-hand side is the groupoid of fppf $G$-torsors over $\sqrt[B/A]{X}$ with scheme total space.

Allowing the system of denominators to vary yields a canonical equivalence of groupoids
\[
    \mathrm{Tors}_{\mathrm{klf}}(X,G)\simeq   \coprod_{A\subseteq B\subseteq A_{\mathbb Q}}    \mathrm{Tors}_{\mathrm{fppf}}^{\mathrm{sch}}    (\sqrt[B/A]{X},G),
\]
where $B$ ranges over all systems of denominators of $A$.
\end{corollary}

\begin{proof}
We show that the constructions of Theorems \ref{T1} and \ref{thm:T2} are quasi-inverse. Starting with a klf $G$-torsor $f:Y\to X$ with $B_f=B$, Theorem \ref{T1} provides a strict morphism $q:Y\to\sqrt[B/A]{X}$ whose underlying morphism is an fppf $G$-torsor. Applying Theorem \ref{thm:T2}, we recover the original log torsor, since $q^*M_{\sqrt[B/A]{X}}\simeq M_Y$ by strictness.

Conversely, let $p:\underline Y\to\sqrt[B/A]{X}$ be an fppf $G$-torsor with scheme total space. By Theorem \ref{thm:T2}, endowing $\underline Y$ with the log structure $M_Y=p^*M_{\sqrt[B/A]{X}}$ gives a klf $G$-torsor $f:Y\to X$ with $B_f=B$. By definition of the tautological log structure, the DF structure associated with $M_Y$, together with the identification $\overline M_Y\simeq f^{-1}B$, is precisely the one defining $p$. Hence the construction of Theorem \ref{T1} recovers $p$ together with its $G$-action.

Both constructions are functorial. Indeed, an isomorphism of log $G$-torsors over $X$ induces an isomorphism of the corresponding DF structures, and an isomorphism of fppf $G$-torsors over $\sqrt[B/A]{X}$ identifies the pullbacks of the tautological log structure. This proves the first equivalence.

Finally, by the uniqueness assertion of Lemma \ref{B_f}, isomorphic klf $G$-torsors have the same canonical denominator. The second equivalence follows.
\end{proof}

\begin{corollary}\label{logflatpurity+root} Let $X$ be a log regular log scheme and let $U$ be its open of triviality. Let $G$ be a finite flat linearly reductive group scheme over $\underline X$. Then there are canonical equivalences of groupoids
\[
    \mathrm{Tors}_{\mathrm{fppf}}(U,G)\simeq    \mathrm{Tors}_{\mathrm{klf}}(X,G)\simeq    \coprod_{A\subseteq B\subseteq A_{\mathbb Q}}    \mathrm{Tors}_{\mathrm{fppf}}^{\mathrm{sch}}    (\sqrt[B/A]{X},G).
\]
\end{corollary}
\begin{proof}
This follows immediately from Theorem \ref{log_purity} and Corollary \ref{cor:equivalence}.
\end{proof}

\subsection{Necessity of linear reductivity in logarithmic flat purity}
In this subsection, we show that the hypothesis of linear reductivity in Theorem \ref{log_purity} is necessary even if one only requires the existence of extensions over a single discrete valuation ring in positive characteristic.\\

Let $k$ be an algebraically closed field of characteristic $p>0$. Let $R=k[[t]]$ and $K=k((t))$, and let $X$ be the log scheme obtained by endowing $\underline X=\Spec R$ with the divisorial log structure induced by its closed point. 

\begin{example}\label{ex:nonextendable-torsors}
The equations
\[
    T_{\alpha_p}: z^p=t^{-1},~~~~T_{\mathbb Z/p\mathbb Z}: y^p-y=t^{-1}
\]
define torsors over $K$ under $\alpha_{p,K}$ and $(\mathbb Z/p\mathbb Z)_K$, respectively, with the translation actions. Neither extends to a klf torsor on $X$. Indeed, for both groups, every klf torsor on $X$ comes from an fppf torsor over $R$ \cite[Example 2.17]{GillibertCo}.

For $\alpha_p$, the Frobenius exact sequence identifies restriction on isomorphism classes of fppf torsors with $R/R^p\to K/K^p$, which is not surjective, since $t^{-1}\notin R+K^p$.

For $\mathbb Z/p\mathbb Z$, every torsor over $R$ is trivial since $R$ is strictly henselian. On the other hand,  we can check that $T_{\mathbb Z/p\mathbb Z}$ has no $K$-point, hence is not trivial.
\end{example}

The following lemma allows us to pass from these two examples to arbitrary finite group schemes.

\begin{lemma}\label{lem:extend-reduction}
Let $G$ be a finite group scheme over $k$ and let $H\subseteq G$ be a finite closed subgroup scheme. Let $P$ be a klf $G$-torsor on $X$. Every reduction of $P_K$ to $H_K$ extends uniquely to a reduction of $P$ to $H$.
\end{lemma}

\begin{proof}
A reduction of the torsor $P$ amounts to a section of the quotient sheaf $P/H$ on the klf site. Let $\sigma_K$ be the section corresponding to the given reduction over $K$.

By \cite[Theorem 2.1]{GillibertTame}, $P$ is represented by an fs log scheme which is Kummer log flat over $X$ and finite on underlying schemes. Applying \cite[Proposition 2.7(2)]{Kato21} to $P\to X$ and the chart $\mathbb N\to R$, $1\mapsto t$, we may choose an integer $n\geq 1$ and an element $u$ satisfying $u^n=t$ such that the pullback
\[
    P_n=P\times_X^{fs}V_n\longrightarrow V_n
\]
is strict, where $V_n$ has underlying scheme $\Spec k[[u]]$ and is endowed with the divisorial log structure induced by $u=0$. Thus $\underline P_n\to\underline V_n$ is an fppf $G$-torsor. The quotient $\underline P_n/H$ is finite over $\underline V_n$, as it is fppf locally isomorphic to $(G/H)\times_k\underline V_n$. By the valuative criterion of properness applied to $\underline P_n/H\to\underline V_n$, the pullback of $\sigma_K$ to $k((u))$ extends uniquely to a section $\sigma_n$ of this quotient over $\underline V_n$. We need to descend $\sigma_n$ to a section defined over $X$. On the overlap
\[
    W_n:=V_n\times_X^{fs}V_n\simeq V_n\times_k\mu_n,
\]
both projections to $V_n$ are strict. The two pullbacks of $\sigma_n$ agree over $u\ne 0$, since they both come from $\sigma_K$. As $\underline W_n$ is flat over $k[[u]]$, the open $u\ne 0$ is schematically dense in $\underline W_n$. Hence the two pullbacks agree everywhere by separatedness of $\underline P_n/H\to\underline V_n$ after base change. Thus $\sigma_n$ descends to a unique section of $P/H$ over $X$ extending $\sigma_K$.
\end{proof}

\begin{corollary}\label{prop:optimality-log-purity}
Let $G$ be a finite $k$-group scheme. The restriction functor
\[
    \mathrm{Tors}_{\mathrm{klf}}(X,G)\longrightarrow    \mathrm{Tors}_{\mathrm{fppf}}(\Spec K,G)
\]
is essentially surjective if and only if $G$ is linearly reductive. In this case it is an equivalence.
\end{corollary}

\begin{proof}
If $G$ is linearly reductive, the indirect implication follows from logarithmic purity Theorem \ref{log_purity}. Conversely, suppose every fppf $G_K$-torsor extends to a klf $G$-torsor on $X$. The same holds for every closed subgroup scheme $H\subseteq G$. Indeed, given an $H_K$-torsor $T_K$, extend the induced torsor $T_K\times^{H_K}G_K$ and apply Lemma \ref{lem:extend-reduction} to its canonical $H_K$-reduction. By Example \ref{ex:nonextendable-torsors}, $G$ contains neither $\alpha_p$ nor $\mathbb Z/p\mathbb Z$. The absence of $\alpha_p$ implies that $G^\circ$ is diagonalizable \cite[IV, \S 3, Lemme 3.7]{DG70}. The absence of $\mathbb Z/p\mathbb Z$ implies by Cauchy's theorem that $G(k)\simeq\pi_0(G)(k)$ has order prime to $p$. Since $k$ is algebraically closed, we have $G\simeq G^\circ\rtimes G_{\mathrm{red}}$, with $G_{\mathrm{red}}\simeq\pi_0(G)$. Thus $G$ is well-split, hence linearly reductive by \cite[Proposition 2.10]{AbrOV}.
\end{proof}

\subsection{Characterisation of linear reductivity via root stacks}
We keep the notations of the previous subsection. Since $A:=\overline M_X$ is supported at the closed point with geometric stalk $\mathbb N$, every fs system of denominators is of the form $B=\frac{1}{n} A$ for a unique $n\geq 1$. 

\begin{corollary}
\label{cor:torsors-over-root-stacks-of-a-trait}
Let $G$ be a finite $k$-group scheme. The following conditions are equivalent.
\begin{enumerate}
    \item $G$ is linearly reductive.
    \item Every fppf $G$-torsor over $\Spec K$ extends, for some $n\geq 1$, to an fppf $G$-torsor on $\sqrt[n]{\Spec R}$ with scheme total space.
    \item Every fppf $G$-torsor over $\Spec K$ extends, for some $n\geq 1$, to an fppf $G$-torsor on  $\sqrt[n]{\Spec R}$, with no condition on its total space.
\end{enumerate}
In (b), the integer $n$ is unique for each generic torsor, and the extension is unique up to a unique isomorphism compatible with the generic identification over $\Spec K$.
\end{corollary}

\begin{proof}
\leavevmode\\
\begin{itemize}
    \item (a)$\implies$ (b):  By  Corollary \ref{prop:optimality-log-purity}, every fppf $G$-torsor over $K$ extends uniquely to a klf $G$-torsor $f$ over $X$. Corollary \ref{cor:equivalence} gives (b) and the uniqueness assertions, with $n$ determined by $B_f=\frac1n A$. 
    \item (b) $\implies (c)$: immediate.
    \item (c) $\implies$ (a): Pulling back an extension of a given $G$-torsor over $\Spec K$ along $\sqrt[\infty]{X}\to\sqrt[n]{X}$ yields an fppf $G$-torsor on $\sqrt[\infty]{X}$. By Theorem \ref{comparison_stacky}, it corresponds to a klf $G$-torsor on $X$ extending the given generic torsor. The conclusion follows from Corollary \ref{prop:optimality-log-purity}.

\end{itemize}
\end{proof}

\section{Tame covers and essentially finite vector bundles}
The goal of this section is to address the following question.

\begin{question}
Let $X$ be an fs log scheme over a field $k$ and set $A:=\overline M_X$. Given a system of denominators $A\hookrightarrow B$, does there exist a finite $k$-group scheme $G$ and a klf $G$-torsor $f:Y\to X$ whose canonical denominator $B_f$ is $B$?
\end{question}

This question is motivated by the work in \cite{BB}. Given a scheme $\underline X$ over a field $k$, a simple normal crossings divisor $D=\bigcup_{i\in I}D_i$ and a collection of positive integers $\mathbf r=(r_i)_{i\in I}$, they ask whether there exists a finite $k$-group scheme $G$ and a tamely ramified $G$-torsor $Y\to\underline X$ with prescribed ramification index $r_i$ along each irreducible component $D_i$ of $D$.

Under mild assumptions on $\underline X$, they provide a necessary and sufficient condition for the existence of such a torsor under a finite abelian group scheme \cite[Theorem 2.8]{BB}. More precisely, for every closed point $x$ of $D$ and every tuple of weights
\[
    \left(\frac{l_i}{r_i}\right)_{i\in I_x},~~~~ 0\leq l_i<r_i,
\]
where $I_x=\{i\in I:x\in D_i\}$, there must exist a basic essentially finite parabolic vector bundle with weights in $\frac{1}{\mathbf r}\mathbb Z^I$ admitting this tuple as a weight at $x$. The main contribution of their work lies in establishing the sufficiency of this condition.

\begin{remark}
\begin{enumerate}
    \item A tamely ramified $G$-torsor in the sense of \cite[Definition 2.2]{BB} is, fppf locally on the base, induced from a Kummer cover with the prescribed ramification data along a monomorphism of group schemes defined over some field extension $k'/k$
\[
    \prod_{i\in I_x}\mu_{r_i}\hookrightarrow G.
\]
By \cite[Proposition 3.5]{BB}, when $G$ is abelian, this amounts to giving an fppf $G$-torsor with scheme total space over the root stack obtained by taking $r_i$-th roots of the components $D_i$ separately. Consequently, by Theorem \ref{thm:T2}, such a torsor naturally gives rise to a klf $G$-torsor over $X$, endowed with the divisorial log structure associated with $D$. The converse fails even when $G$ is abelian. Indeed, consider the klf $\mu_2$-torsor of Example \ref{eg:stacky}, given by $z^2=xy$. Although its ramification index along each coordinate axis is $2$, the definition in \cite{BB} would require, at the origin, a monomorphism
\[
    \mu_2\times\mu_2\hookrightarrow\mu_2,
\]
which is impossible. In this example, the canonical root stack is obtained by taking a square root of the sum $D_1+D_2=V(xy)$, whereas the root stack considered in \cite{BB} is obtained by taking square roots of $D_1$ and $D_2$ separately.
\item The authors point out in \cite[Remark 2.9(3)]{BB} that their comparison \cite[Proposition 3.5]{BB}, and therefore their existence criterion \cite[Theorem 2.8]{BB}, are unlikely to extend to the setting of non-abelian group schemes. By replacing tamely ramified torsors by klf torsors and the prescribed ramification indices by a system of denominators, we obtain in Corollary \ref{cor:equivalence} an analogue of \cite[Proposition 3.5]{BB} for arbitrary finite flat group schemes, without any commutativity assumption. This allows us to establish a non-abelian analogue of their existence criterion in the logarithmic setting.

\item It is introduced in \cite[Definition 9.8]{Ahlqvist} a more general notion of tamely ramified $G$-cover for finite abelian group schemes over a field. In particular, the klf $\mu_2$-torsor of Example \ref{eg:stacky}, given by $z^2=xy$, is a tamely ramified $\mu_2$-cover in their sense. Indeed, the underlying morphism $\underline f:\underline Y\to\underline X$ is finite flat of rank $2$, its stabilizers are contained in $\mu_2$, which is diagonalizable, and
\[
    \underline f_*\mathcal O_{\underline Y}=\mathcal O_{\underline X}\oplus\mathcal O_{\underline X}z\simeq\mathcal O_{\underline X}[\mu_2]
\]
as $\mu_2$-comodules, where the right-hand side is the regular representation of $\mu_2$. The author further generalizes the existence criterion of \cite{BB} by replacing the prescribed ramification indices with birational building data \cite[Theorem 9.18]{Ahlqvist}. Note however that the underlying morphism of schemes of a klf $G$-torsor need not be flat (cf. Example \ref{eg:non-flat}). Thus, even when $G$ is abelian, a klf $G$-torsor need not be a tamely ramified
$G$-cover in the sense of \cite[Definition 9.8]{Ahlqvist}. On the other hand, in \cite{Ahlqvist}, the author works in the more general setting of quasi-integral DF structures, without imposing the fs hypothesis as we do in this paper.
\end{enumerate}
\end{remark}

\begin{example}\label{eg:non-flat} A klf $G$-torsor need not be a tamely ramified $G$-cover in the sense of \cite[Definition 9.8]{Ahlqvist}, even when $G$ is diagonalizable and $X$ is log regular. Let $k$ be a field and consider the Kummer inclusion
\[
    P:=\mathbb N^2+\mathbb N\left(\tfrac12,\tfrac12\right)\hookrightarrow Q:=\tfrac12\mathbb N^2.
\]
It induces a morphism of log schemes $f:Z\to Y$, where
\[
    \underline Y=\Spec k[P]\simeq\Spec k[x,y,z]/(z^2-xy),~~~~ \underline Z=\Spec k[Q]\simeq\mathbb A^2_{s,t},
\]
both endowed with their toric log structures.  Explicitly, $f$ is given by
\[
    x=s^2,~~~~ y=t^2,~~~~ z=st.
\]
Since $Q^{\mathrm{gp}}/P^{\mathrm{gp}}\simeq\mathbb Z/2\mathbb Z$, the morphism $f$ is a klf $\mu_2$-torsor, with $\mu_2$ acting by $(s,t)\mapsto(\lambda s,\lambda t)$. However, the generic fiber of $\underline f$ has degree $2$, whereas its fiber over the origin is
\[
    \Spec k[s,t]/(s^2,t^2,st),
\]
which has degree $3$. Hence $\underline f$ is not flat and therefore fails to be a tamely ramified $\mu_2$-cover in the sense of \cite{Ahlqvist}.
\end{example}
\vspace{0.5cm}

In what follows, we fix the system of denominators $A\hookrightarrow B$ and allow the finite group scheme $G$ to vary. For every geometric point $x:\Spec\Omega\to\underline X$,
we set
\[
    \Lambda_{ x}:=B_{x}^{\mathrm{gp}}/A_{x}^{\mathrm{gp}}.
\]
The geometric residual gerbe of $\sqrt[B/A]{X}$ over $x$ is isomorphic to $\mathcal BD_\Omega(\Lambda_{x})$.\\

By a \textit{parabolic vector bundle of denominator $B$}, we mean a parabolic sheaf corresponding to a vector bundle on $\sqrt[B/A]{X}$ under the Borne-Vistoli correspondence \cite[Theorem 6.1]{BV12}. Its \textit{weights} at $x$ are the characters of $D_\Omega(\Lambda_{x})$ occurring in the restriction of the corresponding vector bundle to the geometric residual gerbe. We say that such a parabolic vector bundle is \textit{essentially finite} if the corresponding vector bundle on $\sqrt[B/A]{X}$ is essentially finite \cite[Definition 7.7]{BV15}.

\begin{theorem}\label{thm:weights}
Let $X$ be an fs log scheme such that $\underline X$ is proper and geometrically connected over a field $k$. Let $A:=\overline M_X\hookrightarrow B$ be a system of denominators and assume that $\sqrt[B/A]{X}$ is inflexible over $k$. Then the following conditions are equivalent.

\begin{enumerate}
\item There exist a finite $k$-group scheme $G$ and an fppf $G$-torsor over $\sqrt[B/A]{X}$ with scheme total space.
\item There exist a finite $k$-group scheme $G$ and a klf $G$-torsor $f:Y\to X$ such that $B_f=B$.
\item For every geometric point $x$ of $\underline X$ with $\Lambda_{x}\ne 0$ and every $\lambda\in\Lambda_{x}$, there exists an essentially   finite parabolic vector bundle of denominator $B$ admitting $\lambda$ as a weight at $x$.
\item There exists a single essentially finite parabolic vector bundle of denominator $B$ whose weights at every geometric point $x$ of $\underline X$ generate $\Lambda_{x}$.
\end{enumerate}

\end{theorem}

\begin{proof}
We follow the strategy in the proof of \cite[Theorem 2.8]{BB}, using their Nori uniformization criterion \cite[Proposition 11]{BB17}. The equivalence of (a) and (b) follows immediately from
Corollary \ref{cor:equivalence}. Since $\sqrt[B/A]{X}$ is proper (since it is finite by Theorem \ref{local_desc_R_B}) and inflexible over $k$, it admits a Nori fundamental gerbe
\[
    \rho:\sqrt[B/A]{X}\longrightarrow\Pi_{\sqrt[B/A]{X}/k}=:\Pi.
\]
By \cite[Theorem 7.9]{BV15}, pullback along $\rho$ induces an equivalence of tensor categories between representations of $\Pi$ and essentially finite vector bundles on $\sqrt[B/A]{X}$.\\

\noindent (a) $\Rightarrow$ (d): let $P\to\sqrt[B/A]{X}$ be an fppf $G$-torsor with scheme total space. Its classifying morphism $c:\sqrt[B/A]{X}\to \mathcal B_kG$ is representable. By the universal property of the Nori fundamental gerbe, $c$ factors through $\Pi$. Hence the pullback $E:=c^*k[G]$ of the regular representation of $G$ is essentially finite.

Let $x:\Spec\Omega\to\underline X$ be a geometric point and choose a lift $r\in\sqrt[B/A]{X}(\Omega)$. Denote by $I_r$ the stabilizer group scheme of $r$. Since $\Omega$ is algebraically closed, the $G_\Omega$-torsor $P_r$ is trivial. Choosing a  trivialization of $P_r$, the representability of $c$ yields a closed immersion
\[
    I_r\simeq D_\Omega(\Lambda_x)\hookrightarrow G_\Omega.
\]
Under this trivialization, the fiber $E_r$ identifies with the restriction to $I_r$ of the regular representation of $G_\Omega$. Restriction of functions therefore induces an $I_r$-equivariant surjection of coordinate rings
\[
    \Omega[G_\Omega]\twoheadrightarrow\Omega[I_r].
\]
Since $I_r$ is diagonalizable, its representations decompose as direct sums of weight spaces \cite[Theorem 12.12(d)]{Milne17}. The above surjection therefore induces a surjection on each weight space
\[
    \Omega[G_\Omega]_\lambda    \twoheadrightarrow\Omega[I_r]_\lambda\simeq\Omega
\]
for every $\lambda\in\Lambda_x$. Consequently, every character of $I_r$ occurs as a weight of $E$ at $x$, proving (d).\\

\noindent (d) $\Rightarrow$ (c): let $E$ be as in (d). Fix a geometric point $ x$ and a character $\lambda\in\Lambda_{x}$. By assumption, $\lambda$ is an integral linear combination of the weights of $E$ at $ x$. Since tensor products add weights and duals negate them, a suitable tensor product of copies of $E$ and $E^\vee$ admits $\lambda$ as a weight at $ x$. Such a tensor product remains essentially finite by \cite[Theorem 7.9]{BV15}.
\vspace{0.5cm}

\noindent (c) $\Rightarrow$ (a): following the argument of \cite[\S 4]{BB}, we show that $\sqrt[B/A]{X}$ is Nori-uniformizable. Let $x$ be a closed point of $\underline X$ and let $r\in\sqrt[B/A]{X}(\Omega)$ be a geometric point lying over $x$. Consider the homomorphism
\[
    I_r\longrightarrow\mathrm{Aut}_\Omega(\rho(r)).
\]
By \cite[Theorem 7.9]{BV15}, its kernel acts trivially on the fiber at $r$ of every essentially finite vector bundle on $\sqrt[B/A]{X}$. By (c), this kernel is therefore contained in the kernel of every character of $I_r$. Since $I_r$ is diagonalizable, the scheme-theoretic intersection of these kernels is trivial. Hence the induced morphism from the residual gerbe at $x$ to $\Pi$ is faithful \cite[Remark 3.21]{BB}.

Since $\sqrt[B/A]{X}$ is inflexible, of finite type over $k$ and has finite inertia, the Nori uniformization criterion of \cite[Propositions 8 and 11]{BB17} yields a finite $k$-group scheme $G$ and an fppf $G$-torsor $P\to\sqrt[B/A]{X}$ with $P$ an algebraic space. As in \cite[Remark 3.6(2)]{BB}, the composite
\[
    P\longrightarrow\sqrt[B/A]{X}\longrightarrow\underline X
\]
is proper and quasi-finite, hence finite. It follows that $P$ is a scheme, proving (a).
\end{proof}

\begin{remark}
The inflexibility assumption ensures the existence of the Nori fundamental gerbe of $\sqrt[B/A]{X}$ \cite[Theorem 5.7]{BV15}. It is automatically satisfied if $\sqrt[B/A]{X}$ is geometrically reduced \cite[Proposition 5.5(b)]{BV15}. This holds, in particular, it is the case when $X$ is log smooth over $k$, such that $\Spec k$ is endowed with the trivial log structure. Indeed, $X_{\bar k}$ is log regular by \cite[\S 7.3(c)]{illusie2002overview}. Hence, since the formation of root stacks commutes with arbitrary base change, $(\sqrt[B/A]{X})_{\bar k}$ is normal by Lemma \ref{log_reg}, and therefore reduced. This applies in particular if $\underline X$ is a normal toric variety with its toric log structure \cite[\S 6.8]{illusie2002overview}.
\end{remark}

\section{A higher-dimensional valuative criterion for proper tame stacks}
Throughout, $X$ is an fs log regular log scheme, with locally noetherian underlying scheme. Let $U \subseteq X$ be the open of triviality. We set $A= \overline M_X$. The goal of this section is to prove a higher-dimensional analogue of the arithmetic valuative criterion for proper tame stacks of \cite{root}. We prove here the relative version of Theorem \ref{TA}.

\begin{theorem}\label{thm:root-stack-lifting} Let $p:\mathcal Y\to\mathcal Z$ be a proper tame morphism of algebraic stacks, and write
\[
    \mathcal Y\xrightarrow{q}\mathcal Y_{rcs}\xrightarrow{\bar p}\mathcal Z
\]
for its relative coarse moduli factorization. Consider a $2$-commutative square
\begin{equation}\label{eq:lifting-square}
\begin{tikzcd}
U \arrow[r, hook] \arrow[d, "f_U"'] & \underline X \arrow[d, "a"] \\ \mathcal Y \arrow[r, "p"'] & \mathcal Z .
\end{tikzcd}
\end{equation}

Then there exist a system of denominators $A\hookrightarrow B$ and a representable morphism $F_B:\sqrt[B/A]{X}\to\mathcal Y$ fitting into a $2$-commutative diagram

\begin{equation}\label{diag}
\begin{tikzcd}
U \arrow[r, hook] \arrow[d, "f_U"']& \sqrt[B/A]{X} \arrow[r, "\pi_B"] \arrow[dl, "F_B"']& \underline X \arrow[d, "a"] \\
\mathcal Y \arrow[rr, "p"'] & & \mathcal Z
\end{tikzcd}
\end{equation}

if and only if the composite $q\circ f_U:U\longrightarrow\mathcal Y_{rcs}$ extends to a morphism $h:\underline X\to\mathcal Y_{rcs}$ over $\mathcal Z$.\\

Moreover, whenever such a lift exists, the denominator $B$ is uniquely
determined as a subsheaf of $A_{\mathbb Q}$, and $F_B$ is unique up to a unique $2$-isomorphism compatible with the identification over $U$. The extension $h$ is also unique up to a unique $2$-isomorphism over $\mathcal Z$.
\end{theorem}

\begin{proof}
Set
\[
    M':=\underline X\times_{\mathcal Z}\mathcal Y,~~~~M:=\underline X\times_{\mathcal Z}\mathcal Y_{rcs},
\]
and denote by $M_0$ the coarse moduli space of $M'$. By the universal property of the coarse moduli space, there is a canonical morphism of algebraic spaces
\[
    \gamma:M_0\longrightarrow M.
\]
We claim that $\gamma$ is finite. Indeed, $M_0$ is proper over $\underline X$ and $M$ is separated over $\underline X$ by \cite[Theorem 6.12]{Rydh13}, applied smooth locally on $\mathcal Z$ for the latter assertion. Hence $\gamma$ is proper. Moreover, $\gamma$ is bijective on geometric points. Thus $\gamma$ is finite.

Diagram (\ref{eq:lifting-square}) induces a section $s_U:U\to M_0$. Clearly, if $s_U$ extends over $\underline X$, so does $\gamma\circ s_U$. Conversely, suppose that $\gamma\circ s_U$ extends to a section $\widetilde{\gamma}:\underline X\to M$. Then $s_U$ induces a section over $U$ of the finite morphism
\[
    \underline X\times_{\widetilde{\gamma},M,\gamma}M_0     \longrightarrow\underline X.
\]
By Lemma \ref{lem:root-stack-normality-and-sections}, this section extends uniquely over $\underline X$. Composing with the second projection yields an extension of $s_U$. Therefore, the section $s_U$ extends over $\underline X$ if and only if $\gamma\circ s_U$ does.

Suppose that a representable lift $F_B$ exists. It induces a morphism $\sqrt[B/A]{X}\to M'$ over $\underline X$. Passing to coarse moduli spaces gives a section $\underline X\to M_0$ extending $s_U$. Composing with $\gamma$ gives a section $\underline X\to M$ corresponding to the required extension $h$. Since $M$ is separated over $\underline X$, and $\underline X$ is reduced with dense open $U$, this section is uniquely determined by its restriction to $U$. This proves the uniqueness of $h$.

Conversely, assume that $h$ exists. By the above argument, $s_U$ extends to a section $\sigma:\underline X\to M_0$, which is unique by separatedness. Set
\[\mathcal T:=\underline X\times_{\sigma,M_0}M'.
\]
By \cite[Corollary 3.3(a)]{AbrOV}, since $M'$ is tame over $\underline X$, the morphism $\mathcal T\to\underline X$ is a coarse moduli morphism. Moreover, $\mathcal T$ is tame over $\underline X$. Indeed, since $M_0\to\underline X$ is a morphism of algebraic spaces, we have
\[
    I_{M'/M_0}\simeq I_{M'/\underline X}.
\]
As $M'\to\underline X$ is tame, the geometric stabilizer criterion \cite[Theorem 3.2(b)]{AbrOV} implies that $M'\to M_0$ is tame. Consequently, $\mathcal T\to\underline X$ is tame by base change.\\

By \cite[Theorem 3.2(d)]{AbrOV}, there exists an \'etale covering $\{\underline X_i\to\underline X\}_{i\in I}$ such that
\[
    \mathcal T_i:=\underline X_i\times_{\underline X}\mathcal T\simeq [V_i/G_i],
\]
where $V_i$ is finite over $\underline X_i$ and $G_i$ is a finite flat linearly reductive group scheme over $\underline X_i$. Endow each $\underline X_i$ with the pullback log structure of that of $X$, and set $A_i:=A|_{\underline X_i}$ and $U_i:=U\times_{\underline X}\underline X_i$. The morphism $U\to M'$ induced by (\ref{eq:lifting-square}) factors through a morphism $g_U:U\to\mathcal T$, since $\sigma$ extends $s_U$. Its restriction
\[
    g_{U_i}:U_i\longrightarrow\mathcal T_i
\]
corresponds to an fppf $G_i$-torsor $P_i\to U_i$ together with a $G_i$-equivariant morphism $P_i\to V_i$. By Corollary \ref{logflatpurity+root}, the torsor $P_i$ extends to an fppf $G_i$-torsor with scheme total space
\[
    \widetilde P_i\longrightarrow \sqrt[B_i/A_i]{X_i}
\]
for a uniquely determined system of denominators $A_i\hookrightarrow B_i$. Let $c_i:\sqrt[B_i/A_i]{X_i}\to \mathcal BG_i$ be its classifying morphism. Consider the projection
\begin{equation}\label{eq:extension-equivariant-map}
    \sqrt[B_i/A_i]{X_i}\times_{c_i,\mathcal BG_i}[V_i/G_i]\longrightarrow \sqrt[B_i/A_i]{X_i},
\end{equation}

where $[V_i/G_i]\to \mathcal BG_i$ is the forgetful morphism. The latter is finite and representable, as its pullback along the fppf covering $\underline X_i\to \mathcal BG_i$ is the finite morphism $V_i\to\underline X_i$. Hence \eqref{eq:extension-equivariant-map} is finite and representable by base change.

A section of \eqref{eq:extension-equivariant-map} amounts to a $G_i$-equivariant morphism $\widetilde P_i\to V_i$. Over $U_i$, such a section is given by the equivariant morphism $P_i\to V_i$. Since $\sqrt[B_i/A_i]{X_i}$ is normal by Lemma \ref{log_reg}, this section extends uniquely over $\sqrt[B_i/A_i]{X_i}$ by Lemma \ref{lem:root-stack-normality-and-sections}. We thus obtain a morphism
\[
    \Phi_i:\sqrt[B_i/A_i]{X_i}\longrightarrow\mathcal T_i
\]
extending $g_{U_i}$. It is representable, since its pullback along the fppf covering $V_i\to\mathcal T_i$ has source $\widetilde P_i$, which is a scheme \cite[\href{https://stacks.math.columbia.edu/tag/04ZP}{Tag 04ZP}]{stacks-project}.\\

It remains to show that these local lifts glue. To do so, we first establish their uniqueness. Suppose that
\[
    \Phi_i': \sqrt[B_i'/A_i]{X_i} \longrightarrow\mathcal T_i
\]
is another representable lift of $g_{U_i}$. Pulling back the $G_i$-torsor $V_i\to\mathcal T_i$ along $\Phi_i'$ gives an fppf $G_i$-torsor
\[
    \widetilde P_i':=\sqrt[B_i'/A_i]{X_i} \times_{\mathcal T_i}V_i\longrightarrow\sqrt[B_i'/A_i]{X_i} 
\]
extending $P_i$. Since $\Phi_i'$ is representable, $\widetilde P_i'$ is an algebraic space. Moreover, it is proper and quasi-finite over $\underline X_i$, hence finite. In particular, $\widetilde P_i'$ is a scheme. By Corollary \ref{cor:equivalence}, the torsors $\widetilde P_i$ and $\widetilde P_i'$ correspond to klf $G_i$-torsors over $X_i$ with canonical denominators $B_i$ and $B_i'$, respectively, and both extend $P_i$. By the uniqueness in logarithmic purity Theorem \ref{log_purity}, we deduce that $  B_i=B_i'$ as subsheaves of $(A_i)_{\mathbb Q}$, and Corollary \ref{cor:equivalence} gives a unique isomorphism
\[
    \widetilde P_i\xrightarrow{\sim}\widetilde P_i'
\]
of fppf $G_i$-torsors over $\sqrt[B_i/A_i]{X_i}$ extending their given identification over $U_i$. Under this identification, the two equivariant morphisms to $V_i$ determine sections of \eqref{eq:extension-equivariant-map} which agree over $U_i$. By Lemma \ref{lem:root-stack-normality-and-sections}, they agree everywhere. We therefore obtain a unique $2$-isomorphism
\[
    \Phi_i\xrightarrow{\sim}\Phi_i'
\]
compatible with the given identifications over $U_i$. This uniqueness argument remains valid after any \'etale base change on $\underline X_i$. In particular, on each overlap $\underline X_{ij}:=\underline X_i\times_{\underline X}\underline X_j$, we may use the pullback of the quotient presentation $\mathcal T_i\simeq[V_i/G_i]$ to compare the restrictions of $\Phi_i$ and $\Phi_j$. It follows that
\[
    B_i|_{\underline X_{ij}}=B_j|_{\underline X_{ij}}.
\]
Thus the $B_i$ glue to a system of denominators $A\hookrightarrow B$ on $\underline X$. Moreover, the unique compatible $2$-isomorphisms between the restrictions of the local lifts satisfy the cocycle condition on triple overlaps by uniqueness. By \'etale descent, the $\Phi_i$ glue to a representable morphism
\[
    \Phi:\sqrt[B/A]{X}\longrightarrow\mathcal T
\]
extending $g_U$. Composing with the representable morphism $\mathcal T\to\mathcal Y$ gives a representable lift $F_B$ as claimed. Finally, any other representable lift induces the same section $\sigma:\underline X\to M_0$ by separatedness of $M_0\to\underline X$, and hence factors through $\mathcal T$. The local uniqueness established above therefore proves the uniqueness of both $B$ and $F_B$.
\end{proof}

\begin{lemma}\label{lem:root-stack-normality-and-sections}
Let $S$ be a normal locally noetherian algebraic stack, let $W\to S$ be a finite representable morphism, and let $V\subseteq S$ be a dense open substack. Then restriction induces a bijection
\[
    \mathrm{Sect}_S(W) \xrightarrow{\sim}   \mathrm{Sect}_V(W\times_S V).
\]
\end{lemma}

\begin{proof}
Uniqueness follows from the separatedness of $W\to S$ and the schematic density of $V$ in $S$. For existence, let $s_V$ be a section over $V$. By uniqueness and smooth descent, it suffices to prove the claim after pullback along a smooth atlas $T\to S$. Since $T$ is normal and locally noetherian, it is a disjoint union of normal integral schemes \cite[\href{https://stacks.math.columbia.edu/tag/033N}{Tag 033N}]{stacks-project}. We may therefore assume that $S$ is a normal integral scheme. Let $\Gamma\subseteq W$ be the reduced closure of the image of $s_V$. The morphism $\Gamma\to S$ is finite and birational. Since $S$ is normal, it is an isomorphism \cite[\href{https://stacks.math.columbia.edu/tag/0AB1}{Tag 0AB1}]{stacks-project}. Its inverse yields the claimed extension of $s_V$.
\end{proof}

\begin{remark}\label{rem:coarse-spaces-base-change}
\leavevmode
\begin{enumerate}
\item If $\mathcal Z=Z$ is an algebraic space, then $\mathcal Y_{rcs}$ coincides with the ordinary coarse moduli space $Y=\mathcal Y_{cs}$. Thus the condition in Theorem \ref{thm:root-stack-lifting} amounts to requiring that the induced morphism $U\to Y$ extend to a morphism $\underline X\to Y$ over $Z$.

    \item If the pullback of $\bar p$ along $a$ is finite, the extension condition in Theorem \ref{thm:root-stack-lifting} is automatic by Lemma \ref{lem:root-stack-normality-and-sections}. In particular, if $\mathcal Y\to\underline X$ is proper and tame and $\mathcal Y_{cs}\to\underline X$ is finite, every    section $U\to\mathcal Y$ over $\underline X$ admits a representable lift $\sqrt[B/A]{X}\longrightarrow\mathcal Y$ over $\underline X$. This includes the case where $\mathcal Y\to\underline X$ is the coarse moduli morphism.
\end{enumerate}
\end{remark}

\begin{example}\label{eg:non-extend-val}
The extension condition in Theorem \ref{thm:root-stack-lifting} is necessary even when the target is a proper scheme. Let $\underline X=\mathbb A^2_k$ be endowed with the divisorial log structure induced by the divisor $xy=0$, and set $U=\mathbb G_{m,k}^2$ its complement. Take $\mathcal Y=Y=\mathbb P^1_k$ and $\mathcal Z=\Spec k$. Consider the morphism
\[
    f_U:U\longrightarrow\mathbb P^1_k,~~~~(x,y)\mapsto[x:y].
\]
If $f_U$ extends to a neighbourhood of the origin, then, depending on the affine chart of $\mathbb P^1_k$ containing its image, either $x/y$ or $y/x$ would belong to $\mathcal O_{\underline X,0}=k[x,y]_{(x,y)}$, which is impossible. Since every morphism $\sqrt[B/A]{X}\to\mathbb P^1_k$ factors through the coarse moduli space $\underline X$, the morphism $f_U$ admits no lift from any root stack of $X$.
\end{example}
\vspace{0.2cm}
The following corollary gives us a sufficient condition for the obstruction identified in Theorem \ref{thm:root-stack-lifting} to vanish. It is motivated by Example \ref{eg:non-extend-val}, where the target is itself a rational curve. We show that, under suitable assumptions on $X$, the absence of rational curves in the geometric fibers of the relative coarse moduli space rules out this obstruction.

\begin{corollary}\label{cor:no-rational-curves-root-lift}
In the setup of Theorem \ref{thm:root-stack-lifting}, assume that $X$ is one of the following:
\begin{enumerate}
    \item A regular integral scheme of finite type over a field $k$, endowed with the divisorial log structure associated with a simple normal crossings divisor $D$.
    \item A split normal toric variety over $k$, endowed with the divisorial log structure associated with its toric boundary $D$.
\end{enumerate}
Set $U:=\underline X\backslash D$ and $M:=\underline X\times_{\mathcal Z}\mathcal Y_{rcs}$. If $M$ is a scheme and no geometric fiber of $M\to\underline X$ contains a rational curve, then the square \eqref{eq:lifting-square} admits a unique representable lift
\[
    F_B:\sqrt[B/A]{X}\longrightarrow\mathcal Y
\]
over $\mathcal Z$ extending $f_U$, in the sense of Theorem \ref{thm:root-stack-lifting}.
\end{corollary}

\begin{proof}
Use the notations of the proof of Theorem \ref{thm:root-stack-lifting}. Since $M_0\to M$ is finite, $M_0$ is a scheme and no geometric fiber of $M_0\to\underline X$ contains a rational curve. It suffices to show that the section $s_{U,cs}:U\to M_0$ induced by \eqref{eq:lifting-square} extends over $\underline X$. If we are in case (a), this follows directly from \cite[Proposition 6.2]{GLL}. Suppose now that $\underline X$ is toric as in case (b). Choose a projective toric resolution
\[
    b:X_{res}\longrightarrow\underline X
\]
which is an isomorphism over the dense torus $U$. Applying the regular case to the proper morphism $M_0\times_{\underline X}X_{res}\to X_{res}$ gives a morphism
\[
    h_{res}:X_{res}\longrightarrow M_0
\]
over $\underline X$ extending $s_{U,cs}$. We claim that $h_{res}$ maps every geometric fiber of $b$ to a single point. Let $x:\Spec\Omega\to\underline X$ be a geometric point. Since $b$ is proper and birational and $\underline X$ is normal, $(X_{res})_x$ is connected \cite[\href{https://stacks.math.columbia.edu/tag/0AY8}{Tag 0AY8}]{stacks-project}. Moreover, every irreducible component of $(X_{res})_x$, endowed with its reduced structure, is a proper toric variety \cite[Proposition 2.7(i)]{dCMM18}.

Fix such an irreducible component. Any two $\Omega$-points of its dense torus can be joined by a chain of copies of $\mathbb G_{m,\Omega}$ by varying one coordinate at a time. By properness of $(X_{res})_x$, each of the resulting morphisms $\mathbb G_{m,\Omega}\to (X_{res})_x$ extends to a morphism $\mathbb P^1_\Omega\to (X_{res})_x$. Since $(M_0)_x$ contains no rational curves, the composite of each of these extended morphisms with $h_{res,x}$ is constant. Consequently, the two points have the same image under $h_{res,x}$. Thus $h_{res,x}$ is constant on the dense torus of each irreducible component, and hence on the entire reduced component by density. The claim follows from the connectedness of $(X_{res})_x$.

The morphism $h_{res}$ is proper since $b$ is proper and $M_0\to\underline X$ is separated \cite[\href{https://stacks.math.columbia.edu/tag/01W6}{Tag 01W6}]{stacks-project}. Let $\Gamma\subseteq M_0$ be its reduced closed image. The morphism $\Gamma\to\underline X$ is proper and birational, as it restricts to an isomorphism over $U$. Moreover, for every geometric point $x$ of $\underline X$, the factorization
\[
    (X_{res})_x\twoheadrightarrow\Gamma_x\hookrightarrow (M_0)_x
\]
and the claim above show that $|\Gamma_x|$ consists of a single point. Consequently, $\Gamma\to\underline X$ is finite, and hence an isomorphism by normality of $\underline X$. The resulting section
\[
    \underline X\xrightarrow{\sim}\Gamma\hookrightarrow M_0
\]
extends $s_{U,cs}$. Composing with the canonical morphism $M_0\to M$ gives the required section of $M\to\underline X$.
\end{proof}

\begin{example}
Corollary \ref{cor:no-rational-curves-root-lift} applies, for instance, when $M\to\underline X$ is one of the following:
\begin{enumerate}
    \item An abelian scheme,
    \item A smooth proper family of geometrically connected curves of genus at least one.
\end{enumerate}
Indeed, in each case, the geometric fibers contain no rational curves. 
\end{example}

We now recover the arithmetic valuative criterion of Bresciani-Vistoli \cite[Theorem 3.1]{root} as a special case of Theorem \ref{thm:root-stack-lifting}.

\begin{corollary}[{Arithmetic valuative criterion for proper tame stacks \cite[Theorem 3.1]{root}}]
Let $R$ be a discrete valuation ring with fraction field $K$. Let $p:\mathcal Y\to\mathcal Z$ be a proper tame morphism of algebraic stacks and suppose given a $2$-commutative square
\[
\begin{tikzcd}
\Spec K \arrow[r,hook] \arrow[d,"f_k"'] & \mathcal \Spec R \arrow[d,"a"] \\
\CY\arrow[r,"p"'] & \mathcal Z 
\end{tikzcd}
\]
There is a unique integer $n\geq 1$ for which $f_K$ admits a representable lift
\[
    F:\sqrt[n]{\Spec R}\longrightarrow\mathcal Y
\]
over $\mathcal Z$. The lift is unique up to a unique $2$-isomorphism, compatible with the restriction to $\Spec K$.
\end{corollary}

\begin{proof}
Endow $\Spec R$ with the divisorial log structure induced by its closed point and write $X$ for the resulting log scheme. It is log regular, with open of triviality $\Spec K$.

Use the notations of the proof of Theorem \ref{thm:root-stack-lifting}. By the valuative criterion of properness for schemes applied to $M_0\to\Spec R$, the section $\Spec K\to M_0$ induced by the given square extends uniquely to a section $\Spec R\to M_0$. Composing with the canonical morphism $M_0\to\mathcal Y_{rcs}$ yields an extension of $q\circ f_K$ over $\mathcal Z$.

Since $A=\overline M_X$ is supported at the closed point of $\Spec R$, with geometric stalk $\mathbb N$, every system of denominators $A\hookrightarrow B$ is of the form $B=\frac1n A$ for a unique integer $n\geq 1$. In particular,
\[
    \sqrt[B/A]{X}\simeq\sqrt[n]{\Spec R}.
\]
The existence and uniqueness of $n$ and $F$ therefore follow from Theorem \ref{thm:root-stack-lifting}.
\end{proof}

In positive characteristic, the existence of the extensions in the arithmetic valuative criterion already characterizes tameness among proper algebraic stacks with finite inertia.

\begin{corollary}
\label{cor:valuative-criterion-for-tameness}
Let $\mathcal X$ be a proper algebraic stack with finite inertia over a field $k$ of characteristic $p>0$. For an algebraically closed extension $\Omega/k$, set $R_{\Omega}:=\Omega[[t]]$ and $K_{\Omega}:=\Omega((t))$. The following conditions are equivalent.
\begin{enumerate}
    \item $\mathcal X$ is tame.
    \item For every such $\Omega$ and every $k$-morphism $\xi:\Spec K_\Omega\to\mathcal X$, there exist $n\geq 1$ and a representable $k$-morphism $\sqrt[n]{\Spec R_{\Omega}}\to\mathcal X$ extending $\xi$.
    \item The extension property in \textup{(b)} holds without requiring the extension to be representable.
\end{enumerate}
\end{corollary}

\begin{proof}
\leavevmode\\
\begin{itemize}
    \item (a) $\implies$ (b): follows from the arithmetic valuative criterion above
\cite[Theorem 3.1]{root}.
    \item (b) $\implies$ (c): immediate.
    \item (c) $\implies$ (a): assume (c). Fix a geometric point $x\in\mathcal X(\Omega)$ and view it as an $\Omega$-point of $\mathcal X_\Omega$.
Its stabilizer $G_x$ is a finite group scheme over $\Omega$ by the finite inertia assumption. Since $\mathcal X_\Omega$ is separated over $\Omega$, the morphism $x:\Spec\Omega\to\mathcal X_\Omega$ is proper by \cite[\href{https://stacks.math.columbia.edu/tag/0CPT}{Tag 0CPT}]{stacks-project}. In particular, its image is closed. There is a closed immersion
\[
    i_x:\mathcal B_\Omega G_x\hookrightarrow\mathcal X_\Omega
\]
by \cite[\href{https://stacks.math.columbia.edu/tag/0H27}{Tag 0H27}]{stacks-project}. Let $P$ be any fppf $G_x$-torsor over $K_\Omega$, with classifying map $c$. Apply \textup{(c)} to the composite
\[
    \Spec K_\Omega\xrightarrow{c} \mathcal B_\Omega G_x\xrightarrow{i_x} \mathcal X_\Omega    \longrightarrow \mathcal X.
\]
Together with the structural map to $\Spec\Omega$, the resulting extension gives an $\Omega$-morphism $F:\sqrt[n]{\Spec R_{\Omega}}\to\mathcal X_\Omega$ extending $i_x\circ c$. Since $F$ extends $i_x\circ c$, the closed substack
\[
    \sqrt[n]{\Spec R_{\Omega}}\times_{\mathcal X_\Omega}\mathcal B_\Omega G_x    \hookrightarrow \sqrt[n]{\Spec R_{\Omega}}
\]
contains the schematically dense open $\Spec K_\Omega$. Consequently, the above closed immersion is an isomorphism, and hence $F$ factors through $i_x$. Since $i_x$ is fully faithful, this factorization extends $c$ and therefore gives an fppf $G_x$-torsor on $ \sqrt[n]{\Spec R_{\Omega}}$ extending $P$. By Corollary \ref{cor:torsors-over-root-stacks-of-a-trait} applied over $\Omega$, the group scheme $G_x$ is linearly reductive. Since this holds for every geometric point of $\mathcal X$, the geometric stabilizer criterion \cite[Theorem 3.2]{AbrOV} implies that $\mathcal X$ is tame.
\end{itemize}
\end{proof}

\begin{example}
Let $E$ be an elliptic curve over an algebraically closed field $k$ of characteristic $p>0$. The group scheme $E[p]$ is finite of rank $p^2$ and contains a closed subgroup scheme isomorphic to $\mathbb{Z}/p\mathbb{Z}$ or $\alpha_p$, according to whether $E$ is ordinary or supersingular. Hence $E[p]$ is not linearly reductive. Consequently, $\mathcal B_k(E[p])$ is a proper algebraic stack with finite inertia which is not tame. By Corollary \ref{cor:valuative-criterion-for-tameness}, it fails to satisfy the arithmetic valuative criterion.
\end{example}

\section{Good reduction of curves and root stacks}\label{Good_red}
In this section, we apply the results of Section \ref{log-torsors=torsors on root stacks} to prove the following:
\begin{theorem}\label{thm:simultaneous-good-reduction} Let $X$ be an fs log regular log scheme with locally noetherian underlying scheme and let $U$ be its open of triviality. Set $A=\overline M_X$. Let $C_U\to U$ be a smooth proper family of geometrically connected curves of genus $g\geq 2$. The following conditions are equivalent.
\begin{enumerate}
    \item For every codimension-one point     $x\in\underline X\backslash U$, the curve induced by $C_U$ over $\mathrm{Frac}(\mathcal O_{\underline X,x}^{sh})$ acquires good reduction after a finite tamely ramified  extension.

    \item There exist a system of denominators $A\hookrightarrow B$ and a representable morphism
    \[
        F_B:\sqrt[B/A]{X}\longrightarrow\mathcal M_g
    \]
    extending the classifying morphism $U \to \CM_g$ of $C_U$.
\end{enumerate}

Moreover, the system of denominators $B$ is unique and $F_B$ is unique up to a unique $2$-isomorphism compatible with the prescribed identification over $U$.
\end{theorem}

\begin{proof}
\begin{itemize}
    \item (b) $\implies$ (a): Let $x$ be as in (a) and set $R_x=\mathcal O_{\underline X,x}^{sh}$. The restriction of $\sqrt[B/A]{X}$ to $\Spec R_x$ is the $n$-th root stack taken along the closed point, for some $n \geq 1$. Since $\mathcal M_g$ is Deligne-Mumford and $F_B$ is representable, the geometric stabilizers of $\sqrt[B/A]{X}$ are finite \'etale, and hence, $n$ is invertible in $R_x$. Pulling back the family along the atlas
\[
    \Spec\bigl(R_x[s]/(s^n-t)\bigr),
\]
where $t$ is a uniformizer of $R_x$, gives the required tame extension. 

\item (a) $\implies$ (b): We follow the construction of \cite[\S 4]{Saito04}. We work Zariski locally on $\underline X$ and choose a prime $\ell\geq 3$ invertible on $\underline X$. Let $J=\mathrm{Pic}^0_{C_U/U}$ be the relative Jacobian of $C_U/U$, which is an abelian scheme of relative dimension $g$ \cite[\S 9.4, Proposition 4]{BLR90}. Let $P_U\subset J[\ell]^{2g}$ be the subscheme of tuples of linearly independent $\ell$-torsion points. Then $P_U\to U$ is a finite \'etale torsor under $H=\mathrm{GL}_{2g}(\mathbb F_\ell)$ acting by change of basis \cite[proof of Theorem 2.1.11]{Olsson12Compactifications}. Such a tuple is precisely a full $\ell$-level  structure on $C_U/U$. Denoting by $M_g[\ell]$ the moduli scheme of smooth proper curves of genus $g$ equipped with such a structure \cite[\S\S 10.5.5-10.5.7]{KatzSarnak99}, we obtain a cartesian diagram
\[
\begin{tikzcd}
P_U \arrow[r, "f_U"] \arrow[d] & M_g[\ell] \arrow[d] \\
U \arrow[r] & \CM_g,
\end{tikzcd}
\]
where the right vertical morphism forgets the level structure and $f_U$ is $H$-equivariant.

By (a), at each codimension-one point of the boundary, the curve acquires good reduction after a finite tame extension. Over the resulting strictly henselian valuation ring, the $\ell$-torsion of the Jacobian is finite \'etale, hence constant. Thus the same extension trivialises $P_U$, showing that the normalization of $\underline X$ in $P_U$ is tamely ramified along the boundary. By logarithmic purity \cite[Theorem 3.3]{Mochizuki99} \cite[Theorem 7.6]{illusie2002overview}, $P_U\to U$ extends uniquely to a Kummer log \'etale $H$-torsor $P\to X$, with $P$ log regular.

By construction, the family $C_U\times_U P_U\to P_U$ admits a full $\ell$-level structure. Since $P$ is log regular, \cite[Theorem 6.1(3)]{Mochizuki99} implies that this family extends to a stable curve $C_P\to\underline P$. Hence, we have an extension $\underline P \to \overline{\CM}_g$. As every codimension-one point of $\underline P$ lies over a codimension-one point of $\underline X$, condition (a) and the uniqueness of stable models imply that $C_P$ is smooth in codimension one. Since the boundary of $\overline{\CM}_g$ is an effective Cartier divisor \cite[Theorem 3.1(i)]{FreixasArithmeticRR}, its pullback to $\underline P$ is an effective Cartier divisor containing no codimension-one point (since $C_P$ is smooth over every codimension-one point of $\underline P$, hence is empty). Thus $C_P$ is smooth. In particular, the morphism $\underline P \to \overline \CM_g$ factors through $\CM_g$.

Since the forgetful morphism $M_g[\ell]\to\CM_g$ is finite \'etale, the normality of $\underline P$ implies that $f_U$ extends uniquely to a morphism $f:\underline P\to M_g[\ell]$ classifying $C_P$ together with its extended level structure. By uniqueness, $f$ is $H$-equivariant and hence induces a representable morphism
\[
    [\underline P/H]\longrightarrow [M_g[\ell]/H]\simeq\CM_g.
\]
By Theorem \ref{T1}, we have $[\underline P/H]\simeq\sqrt[B/A]{X}$, where $B$ is the canonical denominator of $P\to X$. This yields the required representable extension $F_B:\sqrt[B/A]{X}\to\CM_g$.

\medskip
\noindent\textit{Uniqueness.}
Let $F_{B'}:\sqrt[B'/A]{X}\to\CM_g$ be another representable extension. Consider the finite \'etale $H$-torsor
\[
    P'=\sqrt[B'/A]{X}\times_{\CM_g}M_g[\ell]\longrightarrow\sqrt[B'/A]{X}.
\]
By representability of $F_{B'}$, $P'$ is an algebraic space. Moreover, it is finite as the composition of two finite morphisms by Theorem \ref{local_desc_R_B}. Hence, it is a scheme. Endow $P'$ with the pullback of the tautological log structure on $\sqrt[B'/A]{X}$. By Theorem \ref{thm:T2}, $P'\to X$ is a klf $H$-torsor with canonical denominator $B'$. Moreover, since $F_{B'}$ is representable and $\CM_g$ is DM, the root stack $\sqrt[B'/A]{X}$ is DM. Thus, for every geometric point $x$ of $X$, the order of $(B'_x)^{\mathrm{gp}}/A_x^{\mathrm{gp}}$ is invertible at $x$. It follows from the local description of the root stack in Theorem \ref{local_desc_R_B} and the log \'etale chart criterion that $P'\to X$ is Kummer log \'etale, since $P'\to\sqrt[B'/A]{X}$ is strict \'etale. By logarithmic purity \cite[Theorem 7.6]{illusie2002overview}, we obtain an $H$-equivariant isomorphism $P'\simeq P$ over $X$ extending their canonical identification over $U$. Consequently, $B'=B$ by Corollary \ref{cor:equivalence}.

Finally, the uniqueness of $F_B$ up to a unique $2$-isomorphism compatible with the given identification over $U$ follows from the finiteness of the diagonal of $\CM_g$ and Lemma \ref{lem:root-stack-normality-and-sections}. In particular, the local constructions are independent of the choice of $\ell$ and glue over $\underline X$.
\end{itemize}
\end{proof}

\begin{remark}\label{Enhao}
We give a modular interpretation of Theorem \ref{thm:simultaneous-good-reduction}. Let $\CC\to\sqrt[B/A]{X}$ be the smooth proper family of curves classified by $F_B$. Let $x:\Spec\Omega\to\underline X$ be a geometric point lying over a boundary point of arbitrary codimension, with $\Omega$ algebraically closed, and choose a lift $r$ of $x$ to $\sqrt[B/A]{X}$. Set
\[
    H_x:=D_\Omega(B_x^{\mathrm{gp}}/A_x^{\mathrm{gp}}).
\]
Restricting $F_B$ to the residual gerbe of $r$ in the geometric fiber over $x$ yields a representable morphism
\[
    \mathcal B_\Omega H_x\longrightarrow\CM_g,
\]
which amounts to the datum of a smooth proper connected curve $\CC_r$ of genus $g$ equipped with a faithful action of $H_x$ given through the close immersion 
\[    \rho_x:H_x\hookrightarrow\underline{\mathrm{Aut}}_\Omega(\CC_r).
\]
\begin{enumerate}
    \item If $H_x$ is trivial, then $C_U$ has a good reduction in $x$, in the sense that it extends to a proper smooth family of curves over a Zariski neighborhood of $x$ in $\underline X$. Indeed, $B_x=A_x$ by saturation and $B=A$ in a neighborhood of $x$. Conversely, good reduction at $x$ implies that $H_x$ is trivial by the uniqueness assertion of Theorem \ref{thm:simultaneous-good-reduction}. In particular, $C_U$ has good reduction at $x$ whenever $\CC_r$ has trivial automorphism group, since $\rho_x$ is injective.

   \item If $H_x$ is nontrivial, then $C_U$ fails to have good reduction at $x$ but has \textit{potentially good reduction at $x$}. Indeed, as shown in the proof of Theorem \ref{thm:simultaneous-good-reduction}, the family acquires good reduction after a finite Kummer log \'etale covering a Zariski neighborhood of $x$, ramified gently along the boundary. Moreover, since $H_x$ is finite \'etale of order invertible in $\Omega$, the limiting curve $\CC_r$ is a tame abelian cover of the smooth proper curve $\CC_r/H_x$, which has strictly smaller genus by the Riemann-Hurwitz formula.
\end{enumerate}
\end{remark}
\vspace{0.15cm}

\begin{remark}\label{rem:good-reduction-specializations}
In Remark \ref{Enhao}, we considered the question of whether $C_U$ extends to a proper smooth family over a neighborhood of a boundary point. One may also ask what happens when we first restrict the family to a curve passing through that point and meeting $U$. Even when the family does not extend to any neighborhood of the point in $\underline X$, its restriction may have a good reduction along some such curves and it may not have a good reduction along others. We explain how the canonical denominator $B$ allows us to distinguish between these two situations.

Let $R$ be a discrete valuation ring with fraction field $K$, and let $a:\Spec R\to\underline X$ be a morphism sending the generic point into $U$ and the closed point into the boundary. Denote by $a_K:\Spec K\to U$ the induced morphism. We want to determine whether the curve $a_K^*C_U$ has good reduction over $R$.

Endow $\Spec R$ with the divisorial log structure induced by its closed point. Then $a$ induces a morphism of log schemes. Let $x$ be the image under $a$ of a geometric point above the closed point of $\Spec R$. Groupifying the induced homomorphism of characteristic monoids gives a homomorphism
\[
    m_a:A_x^{\mathrm{gp}}\longrightarrow\mathbb Z.
\]
When the log structure of $X$ is associated with a simple normal crossings divisor, let $D_1,\ldots,D_r$ be the irreducible components passing through $x$. Under the identification $A_x^{\mathrm{gp}}\simeq\mathbb Z^r$, we have
\[
    m_a(e_i)=\mathrm{ord}_R(a^*D_i).
\]
Thus, $m_a$ records the intersection multiplicities of $a$ with the boundary components. Denote by $m_{a,\mathbb Q}$ its rational extension. We claim that
\[
    a_K^*C_U\text{ has good reduction over }R~~~~\Longleftrightarrow~~~~m_{a,\mathbb Q}(B_x^{\mathrm{gp}})\subseteq\mathbb Z.
\]

To see this, observe first that $a_K^*C_U$ has good reduction over $R$ if and only if $a$ lifts to $\sqrt[B/A]{X}$. Indeed, if $a$ admits a lift $\widetilde a:\Spec R\to\sqrt[B/A]{X}$, the composite
\[
    \Spec R\xrightarrow{\widetilde a}\sqrt[B/A]{X}\xrightarrow{F_B}\CM_g
\]
classifies a smooth proper model of $a_K^*C_U$. Conversely, suppose that $a_K^*C_U$ admits a smooth proper model over $R$, and let $c:\Spec R\to\CM_g$ be its classifying morphism. With the notation of the proof of Theorem \ref{thm:simultaneous-good-reduction}, choosing $\ell\geq 3$ invertible in $R$, consider the finite \'etale $H$-torsor
\[
    Q:=\Spec R\times_{c,\CM_g}M_g[\ell]\longrightarrow\Spec R.
\]
By construction, $Q_K\simeq\Spec K\times_U P_U$. Since $\underline P\to\underline X$ is finite and $Q$ is normal, Lemma \ref{lem:root-stack-normality-and-sections} implies that the natural projection $Q_K\to P_U$ extends uniquely to an $\underline X$-morphism $Q\to\underline P$. By uniqueness, this morphism is $H$-equivariant and hence induces the desired lift
\[
    \Spec R\simeq[Q/H]\longrightarrow[\underline P/H]\simeq\sqrt[B/A]{X}.
\]

Now, since $a$ maps the generic point into $U$, giving a lift of $a$ to $\sqrt[B/A]{X}$ amounts to extending the morphism of characteristic monoids $a^{-1}A\to\overline M_R$ to a morphism $a^{-1}B\to\overline M_R$. At the geometric closed point, this amounts to extending
\[
    A_{x}\longrightarrow\mathbb N
\]
to a homomorphism $B_x\to\mathbb N$. As $A_x\hookrightarrow B_x$ is Kummer, such an extension is necessarily unique and is given by the restriction of $m_{a,\mathbb Q}$ to $B_x$. It therefore exists if and only if
\[
    m_{a,\mathbb Q}(B_x^{\mathrm{gp}})\subseteq\mathbb Z.
\]
\end{remark}

\begin{example}\label{eg:spec}
This example illustrates how Theorem \ref{thm:simultaneous-good-reduction} and Remark \ref{rem:good-reduction-specializations} can be used to determine which specializations of a family of curves have good reduction. Let $k$ be a field of characteristic different from $2$, and let $C$ be a smooth proper hyperelliptic curve of genus $g\geq 2$ over $k$, with hyperelliptic involution $\iota$. Recall the klf $\mu_2$-torsor $Y \to X$ of Example \ref{eg:stacky} given by $z^2=xy$, with $\underline X=\BA^2_k$ and $U=\BG_m^2$.

Let $C_U:= Y_U\times^{\mu_2} (C \times_k U) $ be the contracted product via the action of $\mu_2$ on $C$ through $\iota$. Then $C_U \to U$ is a smooth proper family of geometrically connected curves of genus $g$, whose classifying morphism is the composite 
\[U \to \mathcal{B}_k\mu_2\to \CM_g\]
where the first morphism classifies the torsor $Y_U \to U$ and the second is induced by the action of $\mu_2$ on $C$. Since this action is faithful, the second morphism is representable. Thus, we get a representable extension

\[
    [\underline Y/\mu_2]\longrightarrow    \mathcal B_k\mu_2\longrightarrow\mathcal M_g
\]

By Example \ref{eg:stacky} and the uniqueness assertion in Theorem \ref{thm:simultaneous-good-reduction}, the canonical denominator at the origin is therefore
\[
    B_0=\mathbb N^2+\mathbb N\left(\tfrac12,\tfrac12\right).
\]

Since $H_0\simeq\mu_2$, it follows from Remark \ref{Enhao} that the family has potentially good reduction at the origin but does not have good reduction there. Indeed, it acquires good reduction after the covering $Y\to X$, over which it becomes constant. Nevertheless, by Remark \ref{rem:good-reduction-specializations}, for any morphism $a:\Spec R\to\underline X$ from the spectrum of a discrete valuation ring with fraction field $K$, sending the closed point to the origin and the generic point into $U$, we have
\[
    a_K^*C_U\text{ has good reduction over }R    ~~~~\Longleftrightarrow~~~~    v_R(a^*x)+v_R(a^*y)\equiv 0\pmod{2}.
\]
In particular, taking $R=k[[t]]$ and considering the morphisms given by $(x,y)=(t,t)$ and $(x,y)=(t,t^2)$, respectively, we see that the restriction of the family to the diagonal $y=x$ has good reduction at the origin, whereas its restriction to the parabola $y=x^2$ does not. This illustrates how the canonical denominator captures relations between the ramification along different boundary components that cannot be recovered from their individual ramification indices alone.
\end{example}

\bibliographystyle{alphaurl}
\bibliography{Prebib.bib}
\end{document}